\documentclass[11pt]{amsart}
\usepackage[margin=1.1in]{geometry}
\usepackage[T1]{fontenc}
\usepackage{lmodern}
\usepackage{amsmath,amssymb,amsthm,booktabs,tikz,enumitem,array}
\usepackage[colorlinks=true,linkcolor=blue,citecolor=blue,urlcolor=blue]{hyperref}

\usepackage[capitalise,nameinlink,noabbrev]{cleveref}
\usetikzlibrary{arrows.meta}
\tikzset{
 vx/.style={circle,draw,fill=black,inner sep=1.4pt},
 zx/.style={circle,draw,thick,fill=white,inner sep=1.4pt},
 px/.style={rectangle,draw,fill=black,inner sep=2.2pt},
 tx/.style={circle,draw,fill=gray!45,inner sep=2pt},
 lb/.style={font=\scriptsize,inner sep=1.5pt},
 capt/.style={font=\footnotesize}
}

\newtheorem{theorem}{Theorem}[section]

\newtheorem{lemma}[theorem]{Lemma}
\newtheorem{corollary}[theorem]{Corollary}
\theoremstyle{definition}
\newtheorem{definition}[theorem]{Definition}
\newtheorem{setting}[theorem]{Setting}
\newtheorem*{claim}{Claim}
\theoremstyle{remark}
\newtheorem{remark}[theorem]{Remark}
\newtheorem{example}[theorem]{Example}
\numberwithin{equation}{section}
\newcommand{\Ba}{\mathbf{a}}
\newcommand{\Bb}{\mathbf{b}}

\newcommand{\x}{\mathbf{x}}

\newcommand{\Ga}{G_{\mathbf{a}}}
\newcommand{\ms}[1]{\{\!\{#1\}\!\}}

\DeclareMathOperator{\reg}{reg}
\newcommand{\sym}[1]{^{(#1)}}

\title[Minh's conjecture]{The regularity of symbolic-ordinary discrepancy of edge ideals and Minh's conjecture}
\author{
Trung Chau
\and
Amit Roy
\and
Kamalesh Saha
}
\date{}

\address{Department of Mathematics, University of Manitoba, 420 Machray Hall, 186 Dysart Road,
Winnipeg, MB R3T 2N2 Canada}
\email{\url{chauchitrung1996@gmail.com}}

\address{Department of Mathematics, SRM University-AP, Amaravati 522240, Andhra Pradesh, India} 
\email{\url{amitiisermohali493@gmail.com}; \url{amit.r@srmap.edu.in}}

\address{Department of Mathematics, SRM University-AP, Amaravati 522240, Andhra Pradesh, India}
\email{\url{kamalesh.saha44@gmail.com}; \url{kamalesh.s@srmap.edu.in}}



\begin{document}

\begin{abstract}
For an edge ideal $I(G)$, we prove an upper bound for the regularity of $I(G)\sym{t}/I(G)^t$ in terms of ordinary powers of the induced graphs that lie outside the closed neighborhoods of odd cycles. Consequently, we obtain the equality $\reg I(G)\sym{t}=\reg I(G)^t$ for any graph $G$ and any integer $t\ge1$, which is known as Minh's conjecture. The argument combines a weighted Hall matching, colon and sum operations with powers of variables, an exchange among maximum-excess independent sets, and the Gallai--Edmonds decomposition of a graph parallelization. 
\end{abstract}

\maketitle

\tableofcontents

\section{Introduction}\label{sec:intro}

Let $G$ be a finite simple graph (no loops, no multiple edges) and $\Bbbk$ a field. Give each vertex $v$ a variable $x_v$ and let $S=\Bbbk[x_v : v\in V(G)]$. The \emph{edge ideal} of $G$ is the ideal generated by the products of the two variables at the ends of each edge:
\[
I(G)=(x_ux_v : \{u,v\}\in E(G)).
\]
The ordinary powers $I(G)^t$, the symbolic powers $I(G)^{(t)}$, and their regularities, which measure algebraic complexity, have been studied extensively, particularly over the past two decades. The following conjecture of Minh appears in \cite{GHOS} and~\cite{MNPTV}, and encapsulates all three concepts.

\begin{quote}
\textbf{Minh's conjecture.} For every finite simple graph $G$ and every $t\ge1$,
\[\reg I(G)\sym{t}=\reg I(G)^t.\]
\end{quote}

Minh's conjecture holds for bipartite graphs, because then $I(G)\sym{t}=I(G)^t$ (Lemma~\ref{fact:SVV}), and for $t=2,3$ and all graphs \cite{MNPTV}. It has also been proved for many well-known classes of graphs \cite{AN,CM20,FMR,GHOS,HPV,JK,KKS,KS,MV,Muta,SF19,SFCW,SFchordal,SFuni}, exemplifying the interests in this conjecture. The quotient module
\[
D_t(G)=I(G)\sym{t}/I(G)^t,
\]
which measures how far the two powers differ, is of great importance. These modules are known as \emph{symbolic-ordinary discrepancy modules} \cite{HaMinh}. They are related via the short exact sequence
\[
0\to D_t(G)\to S/I(G)^t\to S/I(G)\sym{t}\to0,
\]
which shows, by the regularity inequalities for short exact sequences (Lemma~\ref{fact:ses}(2) and~(3)), that, to prove Minh's conjecture for $G$ and $t$, it suffices to show $\reg D_t(G)\le\reg S/I(G)\sym{t}$.

For a vertex set $X$, let $N(X)$ denote the set of vertices outside $X$ adjacent to some vertex of $X$, and $N[X]=X\cup N(X)$. We call an induced odd cycle of $G$ \emph{eligible at power $t$} if its length is at most $2t-1$. The following lemma plays an important role in characterizing when the symbolic and ordinary powers of an edge ideal coincide.
\begin{lemma}[{\cite[Theorem 4.13]{DDGHN}}]\label{lem:nocycle}
If $G$ has no eligible cycle at power $t$, then $D_t(G)=0$.
\end{lemma}
Now, we define
\begin{equation}\label{eq:B}
B_t(G)=\max\bigl\{\,2(t-p)+1+\reg S/I(G\setminus N[C])^p\,\bigr\},
\end{equation}
where the maximum is taken over eligible cycles $C$ and integers $1\le p\le t-1$. Note that the empty maximum is $-\infty$. Moreover, $G\setminus N[C]$ is the induced subgraph on the vertices that are neither on $C$ nor adjacent to it, and we regard its edge ideal as an ideal of the same ring $S$.

The paper primarily focuses on establishing the following upper bound for the regularity of $D_t(G)$.

\begin{theorem}\label{thm:main}
For every finite simple graph $G$, every $t\ge 1$ and every field,
\begin{equation}\label{eq:main}
\reg D_t(G)\le B_t(G).
\end{equation}
\end{theorem}

We develop the tools in Sections~\ref{sec:membership}--\ref{sec:budget} and conclude with the proof of Theorem~\ref{thm:main} in Section~\ref{sec:induction}. After that, we prove Minh's conjecture by induction on the power.

\begin{theorem}[Theorem~\ref{thm:MinhConj}, Minh's conjecture]\label{thm:Minh}
    For every finite simple graph $G$, every $t\ge 1$ and every field, we have
$\reg I(G)\sym{t}=\reg I(G)^t$.
\end{theorem}

Here is a quick idea of the proof. The number $B_t(G)$ is chosen so that this induction works. Each term in~\eqref{eq:B} comes from the induced subgraph $C\sqcup(G\setminus N[C])$: the formula for symbolic powers of sums of ideals in disjoint variables \cite{HNTT} gives $\reg S/I(G)\sym{t}\ge2(t-p)+1+\reg S/I(G\setminus N[C])\sym{p}$, and since $p<t$, the induction hypothesis replaces the symbolic power on the right by the ordinary power $I(G\setminus N[C])^p$. Hence $B_t(G)\le\reg S/I(G)\sym{t}$, so Theorem~\ref{thm:main} gives $\reg D_t(G)\le\reg S/I(G)\sym{t}$. Since the proof of  $\reg D_t(G)\le\reg S/I(G)\sym{t}$ requires the induction hypothesis of the Minh's conjecture itself, we do not state it separately.

We learned that Chen and Hu \cite{ChenHu} recently obtained an affirmative answer to the conjecture independently. Our goals are similar: prove that $\reg D_t(G)\leq \reg S/I(G)\sym{t}$ (with a different bound than our $B_t(G)$), and use the exact sequences to conclude. The middle is where we differ: our bounds are based on an analysis of regularity via local cohomology, while theirs were obtained largely via graph-theoretic tools and module filtrations.

We end the introduction with a plan of the proof of Theorem~\ref{thm:main}.

\noindent
{\bf Plan of the proof of Theorem~\ref{thm:main}:}
The proof works one degree at a time and turns the comparison of $I(G)\sym{t}$ and $I(G)^t$ into a comparison of weighted matching and vertex cover numbers of induced subgraphs of $G$.
We compute $\reg D_t(G)$ from the $\mathbb Z^n$-graded local cohomology of $D_t(G)$. By Lemma~\ref{lem:strand}, $H^i_{\mathfrak m}(D_t(G))_{\mathbf c}$ depends only on the sets $F$ of variables for which $\x^{{\mathbf c}_+}$ lies in $I(G)\sym{t}S_F$ or in $I(G)^tS_F$, and by Lemma~\ref{lem:degreecomplex} these memberships are determined by the weighted matching number $\nu_{\mathbf a}$ and the weighted vertex cover number $\tau_{\mathbf a}$ of induced subgraphs of $G$. Degrees with a negative coordinate are reduced to a smaller graph (Lemma~\ref{lem:links}). In a degree ${\mathbf a}\ge0$ we add to both ideals the powers $x_w^{a_w+1}$, $w\in W$, for a vertex set $W$ determined by an independent set $P$ that maximizes the excess $\mathbf a(P)-\mathbf a(N(P))$; by Lemmas~\ref{lem:delete} and~\ref{lem:deletable} this does not change the local cohomology in degree ${\mathbf a}$ above $B_t(G)$, and the resulting module is handled in Sections~\ref{sec:critical} and~\ref{sec:budget}. When all weights are equal to $1$, the excess of an independent set $F$ is $|F|-|N(F)|$, the difference considered by Zhang, and the independent sets maximizing it are the \emph{critical independent sets} \cite{Zhang}; see also \cite{Larson,LM}. The maximum-excess independent sets used here are a weighted generalization of critical independent sets, and they are the main new ingredient of the proof.

\noindent\textbf{Acknowledgment.} Chau gratefully acknowledges that this research was supported in part by the Pacific Institute for the Mathematical Sciences and a grant from the Simons Foundation International [SFI-MPS-T-Institutes-00020822, OY]. Saha is partially supported by the Anusandhan National Research Foundation (ANRF), Government of India, under the ARG-MATRICS Grant No. ANRF/ARGM/2025/002203/MTR.

\noindent\textbf{AI Disclosure.} ChatGPT-5.6 and 6 Sol were used in this project. The strategy and proofs were developed by ChatGPT. The mathematical arguments and proofs presented here were subsequently written
and independently verified by the authors. This draft also incorporates many suggestions from Claude Opus 5.5. The authors take full responsibility for the correctness
of all results and arguments in the paper.

\section{Background}\label{sec:background}

\subsection{Graphs}
A graph $G$ consists of a finite vertex set $V(G)$ and an edge set $E(G)$. For $X\subseteq V(G)$, the \emph{induced subgraph} $G[X]$ has vertex set $X$ and all edges of $G$ with both ends in $X$; we write $G\setminus X=G[V(G)\setminus X]$.  A subset of $V(G)$ is \emph{independent} if it contains no edge, and a \emph{vertex cover} if it meets every edge. A  set is a vertex cover exactly when its complement is independent, so \emph{minimal} vertex covers are exactly the complements of \emph{maximal} independent sets. A graph is \emph{bipartite} if its vertices split into two independent sets. Two vertex sets are \emph{anticomplete} if they are disjoint and no edge joins them.

\smallskip
\noindent\textbf{Convention.} Throughout, $n=|V(G)|$ and the vertices of $G$ are labelled $x_1,\ldots,x_n$, and each vertex is identified with the variable of the same name, so that $S=\Bbbk[x_1,\ldots,x_n]$. When no index is needed we also use letters such as $u,v,w$ for vertices and write $x_v$ for the corresponding variable. For a vector $\mathbf c\in\mathbb Z^{|V(G)|}$ and the vertex $v=x_i$ we write $c_v=c_i$. For an edge $e=\{x_i,x_j\}$ we write $\x_e=x_ix_j$, and for a vertex set $F$ we write $\x_F=\prod_{x_i\in F}x_i$.

A \emph{matching} is a set of pairwise disjoint edges; the \emph{matching number} of a graph is the largest size of a matching.   A matching is \emph{perfect} if it covers every vertex. A graph is \emph{factor-critical} if deleting any one vertex leaves a graph with a perfect matching; such a graph has an odd number of vertices. For example, a triangle is factor-critical (deleting any vertex leaves an edge), while a single edge is not (deleting a vertex leaves one vertex, which has no perfect matching). Two disjoint triangles are anticomplete; a triangle and an edge sharing a vertex are not.

We record some standard graph-theoretic results below.

\begin{lemma}\label{fact:oddcycle}
    A graph is bipartite if and only if it has no odd cycle. A shortest odd cycle of a graph is an induced subgraph.
\end{lemma}

\begin{lemma}[Gallai--Edmonds structure theorem {\cite[Theorem 3.2.1]{LP}}]\label{fact:GE}
Let $\Gamma$ be a graph. Let $D_\Gamma$ be the set of vertices missed by at least one maximum matching, $A_\Gamma=N(D_\Gamma)$, and $C_\Gamma$ the remaining vertices. Then every component of $\Gamma[D_\Gamma]$ is factor-critical, $\Gamma[C_\Gamma]$ has a perfect matching, and the number of vertices left uncovered by a maximum matching equals the number of components of $\Gamma[D_\Gamma]$ minus $|A_\Gamma|$.
\end{lemma}

\subsection{Monomial ideals, powers and symbolic powers}
 The \emph{support} of a monomial $\x^{\mathbf a}$ is the set of vertices $v$ with $a_v>0$.

The primary decomposition of an edge ideal is $I(G)=\bigcap_C P_C$ over minimal vertex covers $C$ of $G$, where $P_C=(x_v:v\in C)$. These $P_C$ are the minimal primes of $I(G)$, and the \emph{$t$-th symbolic power} is
\[
I(G)\sym{t}=\bigcap_{C\ \text{minimal vertex cover}} P_C^{\,t}.
\]

\begin{lemma}[{\cite[Lemma~2.6]{BCGHJNSVV}}]\label{lem:symmember}
A monomial $\x^{\mathbf a}$ lies in $P_C^t$ exactly when $\sum_{v\in C}a_v\ge t$. Hence $\x^{\mathbf a}\in I(G)\sym{t}$ exactly when $\sum_{v\in C}a_v\ge t$ for every minimal vertex cover $C$, equivalently for every vertex cover $C$.
\end{lemma}


\begin{lemma}[{\cite[Theorem 5.9]{SVV}}]\label{fact:SVV}
A graph $G$ is bipartite if and only if $I(G)\sym{t}=I(G)^t$ for all $t\ge1$.
\end{lemma}

\subsection{Gradings, resolutions and regularity}
The ring $S$ is \emph{$\mathbb Z^n$-graded}: the monomial $\x^{\mathbf a}$ has degree ${\mathbf a}$. Monomial ideals and their quotients inherit this grading. Taking total degree $|{\mathbf a}|=\sum_v a_v$ gives the usual $\mathbb Z$-grading.

\begin{definition}\label{def:reg}
Let $M$ be a finitely generated graded $S$-module. It has a minimal graded free resolution
$\cdots\to F_1\to F_0\to M\to0$ with $F_i=\bigoplus_j S(-j)^{\beta_{i,j}(M)}$; the numbers $\beta_{i,j}(M)$, the \emph{graded Betti numbers}, do not depend on the choice of resolution. The \emph{regularity} is
\[
\reg M=\max\{\,j-i:\beta_{i,j}(M)\neq0\,\}
\]
with the convention $\reg 0=-\infty$.
\end{definition}

\begin{lemma}[{\cite[Corollary 20.19]{EisCA}}]\label{fact:ses}
For a short exact sequence $0\to A\to B\to C\to0$ of finitely generated graded modules:
\begin{enumerate}
    \item  $\reg A\le\max\{\reg B,\reg C+1\}$; 
    \item $\reg B\le\max\{\reg A,\reg C\}$; 
    \item $\reg C\le\max\{\reg A-1,\reg B\}$.
\end{enumerate}
\end{lemma}

\begin{lemma}[Restriction lemma {\cite[Lemma 4.4]{HHZ}}]\label{fact:restriction}
Let $J$ be a monomial ideal and $X$ a set of variables. Let $J|_X$ be the ideal generated by the monomials of $J$ that involve only variables in $X$. Then $\beta_{i,\mathbf b}(J|_X)=\beta_{i,\mathbf b}(J)$ for every $\mathbf b\in\mathbb Z_{\geq 0}^n$ supported in $X$, and $\beta_{i,\mathbf b}(J|_X)=0$ for every other $\mathbf b$. Consequently $\reg J|_X\le\reg J$ and $\reg S/J|_X\le\reg S/J$.
\end{lemma}

\subsection{Local cohomology}\label{sec:lc}
For a set $F$ of vertices, $S_F$ denotes $S$ with the variables $x_v$, $v\in F$, inverted, and for a module $M$, $M_F=M\otimes_SS_F$. This is called \emph{localization}. Fix an order on the vertices. The \emph{Čech complex} of $M$ is
\[
0\to M\to\bigoplus_{|F|=1}M_F\to\bigoplus_{|F|=2}M_F\to\cdots\to M_{V(G)}\to0,
\]
whose map from the $F$-summand to the $F\cup\{v\}$-summand ($v\notin F$) is the natural map $M_F\to M_{F\cup\{v\}}$ times $(-1)^{|\{u\in F:u<v\}|}$. Its cohomology in position $i$ is the \emph{local cohomology} $H^i_{\mathfrak m}(M)$ \cite[Theorem 3.5.6]{BH}. All maps preserve the $\mathbb Z^n$-grading, so $H^i_{\mathfrak m}(M)=\bigoplus_{{\mathbf a}\in\mathbb Z^n}H^i_{\mathfrak m}(M)_{\mathbf a}$. The point is that regularity can be determined via local cohomology (\cite[Theorem~4.3]{EisSyz}):
\begin{equation}\label{eq:reg}
\reg M=\max\{\,e+i : H^i_{\mathfrak m}(M)_e\neq0,\, e\in \mathbb{Z}\}=\max\{\,|{\mathbf a}|+i:H^i_{\mathfrak m}(M)_{\mathbf a}\neq0,\ {\mathbf a}\in\mathbb Z^n\}.
\end{equation}
In fact, in this article, this shall be treated as our definition of regularity. We recall two standard results about local cohomology.

\begin{lemma}\label{fact:lc}
From \cite[proof of Theorem A1.3]{EisSyz} and \cite[Corollary A1.2]{EisSyz}, we have the following.
    \begin{enumerate}
        \item A short exact sequence $0\to A\to B\to C\to0$ of $\mathbb Z^n$-graded modules with degree-preserving maps gives, for each ${\mathbf c}\in\mathbb Z^n$, a long exact sequence
\[
\cdots\to H^i_{\mathfrak m}(A)_{\mathbf c}\to H^i_{\mathfrak m}(B)_{\mathbf c}\to H^i_{\mathfrak m}(C)_{\mathbf c}\to H^{i+1}_{\mathfrak m}(A)_{\mathbf c}\to\cdots.
\]

\item For every $S$-module $N$, each element of $H^i_{\mathfrak m}(N)$ is annihilated by a power of $\mathfrak m$.
    \end{enumerate}
\end{lemma}

\subsection{Local cohomology of monomial quotients}\label{sec:strands}
Throughout this subsection $J_2\subseteq J_1$ are monomial ideals of $S$ ($J_1=S$ is allowed) and $M=J_1/J_2$. For ${\mathbf c}\in\mathbb Z^{|V(G)|}$, let $Z({\mathbf c})=\{v:c_v<0\}$ be its set of negative coordinates and ${\mathbf c}_+$ be $\mathbf c$'s positive part, i.e.,  $({\mathbf c}_+)_v=\max(c_v,0)$. We call a vertex set $F$ \emph{${\mathbf c}$-active for $M$} if $Z({\mathbf c})\subseteq F$, $\x^{{\mathbf c}_+}\in J_1S_F$ and $\x^{{\mathbf c}_+}\notin J_2S_F$.

The following lemma is the algebraic content of Takayama's formula \cite[Theorem 1]{Takayama} and has common techniques as in \cite[Lemma~3.6]{HaMinh}: the degree-${\mathbf c}$ part of the local cohomology of a monomial quotient only depends on which localizations contain the monomial $\x^{{\mathbf c}_+}$. Results in \cite{HaMinh} were stated using degree complexes, while ours shall use the Čech complex. We shall provide self-contained proofs instead of relying on a translation from \cite{HaMinh}. 

\begin{lemma}\label{lem:strand}
Let $J_2\subseteq J_1$ be monomial ideals of $S$, $M=J_1/J_2$, and ${\mathbf c}\in\mathbb Z^{|V(G)|}$.  Then the degree-${\mathbf c}$ part of the Čech complex of $M$ has a basis $\{e_F\}$ indexed by the ${\mathbf c}$-active sets, where $e_F$ is the class of $\x^{\mathbf c}$ in $M_F$, with $e_F$ in position $|F|$, and differential
\[
e_F\longmapsto\sum_{v\notin F,\ F\cup\{v\}\ \text{active}}(-1)^{|\{u\in F:u<v\}|}\,e_{F\cup\{v\}}.
\]
In particular $H^i_{\mathfrak m}(M)_{\mathbf c}$ depends only on $Z({\mathbf c})$ and on the sets $\{F: \x^{{\mathbf c}_+}\in J_kS_F\}$, $k=1,2$; and if no set is ${\mathbf c}$-active, then $H^i_{\mathfrak m}(M)_{\mathbf c}=0$ for all $i$.
\end{lemma}

\begin{proof}
Fix a vertex set $F$. Since localization is exact, $M_F\cong J_1S_F/J_2S_F$. We first describe the degree-${\mathbf c}$ part of $S_F$. The ring $S_F$ has a $\Bbbk$-basis consisting of the monomials $\x^{\mathbf b}$ with $\mathbf b\in\mathbb Z^n$ and $b_i\ge0$ for every $x_i\notin F$. Hence
\[
(S_F)_{\mathbf c}=\begin{cases}\Bbbk \x^{\mathbf c}&\text{if }Z({\mathbf c})\subseteq F,\\ 0&\text{otherwise.}\end{cases}
\]
Since $J_kS_F$ is a monomial ideal of $S_F$, its degree-${\mathbf c}$ part is $\Bbbk\x^{\mathbf c}$ if $\x^{\mathbf c}\in J_kS_F$, and $0$ otherwise. Now suppose $Z({\mathbf c})\subseteq F$. Then
\[
\x^{\mathbf c}=\x^{{\mathbf c}_+}\cdot\prod_{x_i\in Z({\mathbf c})}x_i^{c_i},
\]
and the second factor is a unit of $S_F$. Hence, for $k=1,2$, $\x^{\mathbf c}\in J_kS_F$ if and only if $\x^{{\mathbf c}_+}\in J_kS_F$. Consequently,
\[
(M_F)_{\mathbf c}=\frac{(J_1S_F)_{\mathbf c}}{(J_2S_F)_{\mathbf c}}=\begin{cases}\Bbbk\cdot e_F&\text{if $F$ is ${\mathbf c}$-active},\\ 0&\text{otherwise},\end{cases}
\]
where $e_F$ denotes the class of $\x^{\mathbf c}$. Thus the degree-${\mathbf c}$ part of the Čech complex has the basis $\{e_F: F\text{ is ${\mathbf c}$-active}\}$, with $e_F$ in position $|F|$.

Next, let $F$ be ${\mathbf c}$-active and $v\notin F$. The component of the Čech differential from $M_F$ to $M_{F\cup\{v\}}$ is the natural map multiplied by $(-1)^{|\{u\in F:u<v\}|}$ (Section~\ref{sec:lc}). The natural map sends the class of $\x^{\mathbf c}$ in $M_F$ to the class of $\x^{\mathbf c}$ in $M_{F\cup\{v\}}$. This class is $e_{F\cup\{v\}}$ if $F\cup\{v\}$ is ${\mathbf c}$-active, and it is $0$ otherwise, because then $(M_{F\cup\{v\}})_{\mathbf c}=0$. This gives the displayed formula for the~differential.

The basis and the differential are determined by $Z({\mathbf c})$ and by the sets $\{F:\x^{{\mathbf c}_+}\in J_kS_F\}$, $k=1,2$. If no set is ${\mathbf c}$-active, the degree-${\mathbf c}$ part of the Čech complex is zero, and hence $H^i_{\mathfrak m}(M)_{\mathbf c}=0$ for all $i$.
\end{proof}

\begin{example}\label{ex:strand}
Let $S=\Bbbk[x_u,x_v]$ (the graph is one edge $\{u,v\}$), $J_1=S$, $J_2=(x_ux_v)$, so $M=S/(x_ux_v)$. In degree ${\mathbf c}=(0,0)$ the monomial is $\x^{\mathbf c}=1$. It lies in $J_1S_F$ for every $F$. It does not lie in $J_2S_F$ for $F=\emptyset$, $\{u\}$ or $\{v\}$ (inverting $x_u$ turns $(x_ux_v)$ into $(x_v)$), but it does for $F=\{u,v\}$, where $x_ux_v$ is a unit. So the active sets are $\emptyset,\{u\},\{v\}$, and the strand is
\[
0\to \Bbbk e_\emptyset\to  \Bbbk e_{\{u\}}\oplus \Bbbk e_{\{v\}}\to0,\qquad e_\emptyset\mapsto e_{\{u\}}+e_{\{v\}}.
\]
Its cohomology is $H^0=0$ and $H^1=\Bbbk$. So $H^1_{\mathfrak m}(S/(x_ux_v))_{(0,0)}=\Bbbk$, which gives the term $0+1=1$ in \eqref{eq:reg}, and indeed $\reg S/(x_ux_v)=1$. In degree ${\mathbf c}=(-1,0)$ every active set must contain $u$; only $\{u\}$ qualifies, giving $H^1_{\mathfrak m}(M)_{(-1,0)}=\Bbbk$, which gives the term $-1+1=0$.

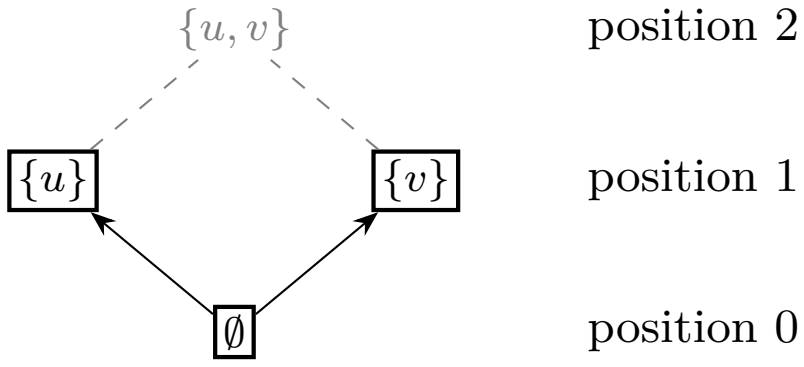
\begin{center}
\begin{tikzpicture}[scale=1]
\node[draw,thick,lb] (e) at (0,0) {$\emptyset$};
\node[draw,thick,lb] (u) at (-1.2,1) {$\{u\}$}; \node[draw,thick,lb] (v) at (1.2,1) {$\{v\}$};
\node[lb,gray] (uv) at (0,2) {$\{u,v\}$};
\draw[-{Stealth}] (e)--(u); \draw[-{Stealth}] (e)--(v);
\draw[gray,dashed] (u)--(uv) (v)--(uv);
\node[capt,anchor=west] at (2.2,0) {position $0$};
\node[capt,anchor=west] at (2.2,1) {position $1$};
\node[capt,anchor=west] at (2.2,2) {position $2$};
\end{tikzpicture}\\[-2pt]
{\footnotesize Boxed: the active sets in degree $(0,0)$; arrows: the differential.}
\end{center}
\end{example}

The next corollary transfers local cohomology in one degree to a quotient over a smaller polynomial ring, once the active sets and the memberships match. 

\begin{corollary}\label{cor:compare}
Let $M=J_1/J_2$ be as in Lemma~\ref{lem:strand}, let ${\mathbf c}\in\mathbb Z^{|V(G)|}$ and set $Z=Z({\mathbf c})$. Let $V'\subseteq V(G)\setminus Z$, $S'=\Bbbk[x_v:v\in V']$, let $J_2'\subseteq J_1'$ be monomial ideals of $S'$ ($J_1'=S'$ allowed), $M'=J_1'/J_2'$, and ${\mathbf c}'\in\mathbb Z_{\geq 0}^{|V'|}$. Suppose
\begin{enumerate}
\item every ${\mathbf c}$-active set for $M$ is contained in $Z\cup V'$, and
\item for every $F'\subseteq V'$ and $k=1,2$: $\x^{{\mathbf c}_+}\in J_kS_{Z\cup F'}$ if and only if $\x^{{\mathbf c}'}\in J_k'S'_{F'}$.
\end{enumerate}
Then $\dim_\Bbbk H^i_{\mathfrak m}(M)_{\mathbf c}=\dim_\Bbbk H^{i-|Z|}_{\mathfrak m_{V'}}(M')_{{\mathbf c}'}$ for every $i$, where $\mathfrak m_{V'}$ is the maximal homogeneous ideal of $S'$.
\end{corollary}

\begin{proof}
Let $F$ be a ${\mathbf c}$-active set for $M$. By definition $Z\subseteq F$, and by (1) $F\subseteq Z\cup V'$. Hence $F=Z\sqcup F'$ with $F'=F\setminus Z\subseteq V'$. Since $F$ is ${\mathbf c}$-active, $\x^{{\mathbf c}_+}\in J_1S_{Z\cup F'}$ and $\x^{{\mathbf c}_+}\notin J_2S_{Z\cup F'}$. By (2), $\x^{{\mathbf c}'}\in J_1'S'_{F'}$ and $\x^{{\mathbf c}'}\notin J_2'S'_{F'}$. Since ${\mathbf c}'$ has no negative entries, this means that $F'$ is ${\mathbf c}'$-active for $M'$. Conversely, if $F'\subseteq V'$ is ${\mathbf c}'$-active for $M'$, then (2) shows that $Z\cup F'$ is ${\mathbf c}$-active for $M$. Therefore
\[
\alpha: F\longmapsto F\setminus Z
\]
is a bijection from the ${\mathbf c}$-active sets for $M$ to the ${\mathbf c}'$-active sets for $M'$, and $|\alpha(F)|=|F|-|Z|$.

Order the vertices so that every vertex of $Z$ comes after every vertex outside $Z$. This changes the Čech complex only up to isomorphism: the Čech complex is the tensor product of the complexes $0\to S\to S_{x_i}\to0$, and reordering the factors of a tensor product of complexes gives an isomorphic complex \cite[§3.5]{BH}. Let $F$ be ${\mathbf c}$-active and $v\notin F$ with $F\cup\{v\}$ active. Then $v\notin Z$, since $Z\subseteq F$. As every vertex of $Z$ comes after $v$,
\[
|\{u\in F:u<v\}|=|\{u\in F\setminus Z:u<v\}|.
\]
By Lemma~\ref{lem:strand}, applied to $M$ and to $M'$, the assignment $e_F\mapsto e_{\alpha(F)}$ is therefore an isomorphism from the degree-${\mathbf c}$ part of the Čech complex of $M$, shifted by $|Z|$ positions, to the degree-${\mathbf c}'$ part of the Čech complex of $M'$. Taking cohomology in position $i$ gives $\dim_\Bbbk H^i_{\mathfrak m}(M)_{\mathbf c}=\dim_\Bbbk H^{i-|Z|}_{\mathfrak m_{V'}}(M')_{{\mathbf c}'}$.
\end{proof}

The next lemma is a criterion for the vanishing of local cohomology in one degree. 

\begin{lemma}\label{lem:apex}
Let $M=J_1/J_2$ be as in Lemma~\ref{lem:strand}, let ${\mathbf c}\in\mathbb Z^{|V(G)|}$, and let $z$ be a vertex with $c_z\ge0$. Suppose that for every $F$ not containing $z$ and $k=1,2$,
\[
\x^{{\mathbf c}_+}\in J_kS_{F\cup\{z\}}\ \Longrightarrow\ \x^{{\mathbf c}_+}\in J_kS_F .
\]
Then $H^i_{\mathfrak m}(M)_{\mathbf c}=0$ for every $i$.
\end{lemma}

\begin{proof}
Let $N=M_{x_z}$ be the module obtained from $M$ by inverting $x_z$. It is again $\mathbb Z^n$-graded, and $N_F=M_{F\cup\{z\}}$ for every vertex set $F$. The natural map $M\to N$ induces a morphism of Čech complexes $\varphi$ whose component on the $F$-summand is the natural map $M_F\to N_F=M_{F\cup\{z\}}$.

We claim that, for every $F$, the set $F$ is ${\mathbf c}$-active for $M$ if and only if $F\cup\{z\}$ is ${\mathbf c}$-active for $M$. If $z\in F$, there is nothing to prove. Let $z\notin F$. Since $c_z\ge0$, we have $Z({\mathbf c})\subseteq F$ if and only if $Z({\mathbf c})\subseteq F\cup\{z\}$. Since $S_F\subseteq S_{F\cup\{z\}}$, we have $J_kS_F\subseteq J_kS_{F\cup\{z\}}$, so $\x^{{\mathbf c}_+}\in J_kS_F$ implies $\x^{{\mathbf c}_+}\in J_kS_{F\cup\{z\}}$; the reverse implication is the hypothesis. Hence the two conditions defining activity agree for $F$ and for $F\cup\{z\}$, and the claim follows.

By the proof of Lemma~\ref{lem:strand}, $(M_F)_{\mathbf c}=\Bbbk\cdot e_F$ if $F$ is active and $0$ otherwise, and likewise $(N_F)_{\mathbf c}=(M_{F\cup\{z\}})_{\mathbf c}=\Bbbk\cdot e_{F\cup\{z\}}$ if $F\cup\{z\}$ is active and $0$ otherwise. The component $(M_F)_{\mathbf c}\to(N_F)_{\mathbf c}$ of $\varphi$ sends the class of $\x^{\mathbf c}$ to the class of $\x^{\mathbf c}$, that is, $e_F\mapsto e_{F\cup\{z\}}$. By the claim, each component of $\varphi$ in degree ${\mathbf c}$ is an isomorphism (between two one-dimensional spaces, or between two zero spaces). Since $\varphi$ is a morphism of complexes, it induces isomorphisms
\[
H^i_{\mathfrak m}(M)_{\mathbf c}\cong H^i_{\mathfrak m}(N)_{\mathbf c}\qquad\text{for every }i.
\]
Finally, we show that $H^i_{\mathfrak m}(N)=0$. Since $x_z$ is a unit on $N$, multiplication by $x_z$ is bijective on $N$, and hence, by functoriality, on $H^i_{\mathfrak m}(N)$. Let $\eta\in H^i_{\mathfrak m}(N)$. By Lemma~\ref{fact:lc}(2), there is $s\ge1$ with $\mathfrak m^s\eta=0$; in particular $x_z^s\eta=0$. Since multiplication by $x_z^s$ is injective on $H^i_{\mathfrak m}(N)$, we get $\eta=0$. Therefore $H^i_{\mathfrak m}(M)_{\mathbf c}=0$ for every $i$.
\end{proof}

\begin{example}
Let $S=\Bbbk[x_u,x_v]$, $J_1=S$, $J_2=(x_u)$ and ${\mathbf c}=(0,0)$. Whether $1\in(x_u)S_F$ depends only on whether $u\in F$, so the hypothesis of Lemma~\ref{lem:apex} holds with $z=v$, and Lemma~\ref{lem:apex} with $z=v$ gives $H^i_{\mathfrak m}(S/(x_u))_{(0,0)}=0$. Directly: the active sets are $\emptyset$ and $\{v\}$, and the strand $\Bbbk\,e_\emptyset\to \Bbbk\,e_{\{v\}}$ is an isomorphism. This matches $S/(x_u)\cong \Bbbk[x_v]$, whose only local cohomology $H^1$ lives in degrees with negative $v$-coordinate.
\end{example}

Next we obtain an exact sequence that generalizes a useful one in the study of monomial ideals (see, e.g., \cite[Lemma 2.10]{DHS}).

\begin{lemma}\label{lem:colonsum}
Let $J_2\subseteq J_1$ be monomial ideals of $S$ and $M=J_1/J_2$. For a monomial $f$ of degree $\mathbf d\in\mathbb Z_{\geq 0}^n$ there is an exact sequence of graded modules
\[
0\longrightarrow\frac{J_1:f}{J_2:f}(-\mathbf d)\xrightarrow{\ \cdot f\ }\frac{J_1}{J_2}\longrightarrow\frac{J_1+(f)}{J_2+(f)}\longrightarrow0 .
\]
If $f=x_v^b$ and ${\mathbf c}\in\mathbb Z^{|V(G)|}$ has $c_v<0$, then $\dim_\Bbbk H^i_{\mathfrak m}\bigl((J_1:f)/(J_2:f)\bigr)_{\mathbf c}=\dim_\Bbbk H^i_{\mathfrak m}(M)_{\mathbf c}$ for every $i$.
\end{lemma}

\begin{proof}
For $k=1,2$ put $N_k=J_k:f$. Since $J_2\subseteq J_1$, we have $N_2\subseteq N_1$. Define
\[
\mu:\frac{N_1}{N_2}(-\mathbf d)\longrightarrow\frac{J_1}{J_2},\qquad g+N_2\longmapsto fg+J_2 .
\]
\emph{$\mu$ is well defined and degree preserving.} If $g\in N_1$, then $fg\in J_1$; if $g\in N_2$, then $fg\in J_2$. An element of degree $\mathbf b$ of $(N_1/N_2)(-\mathbf d)$ has degree $\mathbf b-\mathbf d$ in $N_1/N_2$, and its image has degree $\mathbf b-\mathbf d+\mathbf d=\mathbf b$.

\emph{$\mu$ is injective.} If $fg\in J_2$, then $g\in J_2:f=N_2$.

\emph{The cokernel of $\mu$.} The image of $\mu$ is $(fN_1+J_2)/J_2$. We claim that $fN_1=J_1\cap(f)$. Clearly $fN_1\subseteq J_1\cap(f)$. Conversely, if $h\in J_1\cap(f)$, then $h=fg$ with $fg\in J_1$, so $g\in N_1$ and $h\in fN_1$. Hence the cokernel of $\mu$ is $J_1/(J_2+J_1\cap(f))$. Next, since $J_2\subseteq J_1$,
\[
J_2+\bigl(J_1\cap(f)\bigr)=J_1\cap\bigl(J_2+(f)\bigr).
\]
Indeed, the inclusion $\subseteq$ is clear. Conversely, if $h\in J_1$ and $h=j+g$ with $j\in J_2$ and $g\in(f)$, then $g=h-j\in J_1\cap(f)$, so $h\in J_2+(J_1\cap(f))$. Finally, by the second isomorphism theorem and $J_2\subseteq J_1$,
\[
\frac{J_1}{J_1\cap(J_2+(f))}\cong\frac{J_1+J_2+(f)}{J_2+(f)}=\frac{J_1+(f)}{J_2+(f)} .
\]
This proves the exactness of the sequence.

For the second statement, let $f=x_v^b$, let ${\mathbf c}\in\mathbb Z^{|V(G)|}$ with $c_v<0$, and let $F$ be a vertex set with $Z({\mathbf c})\subseteq F$. Since $c_v<0$, we have $v\in Z({\mathbf c})\subseteq F$, so $f$ is a unit of $S_F$. We claim that $(J_k:f)S_F=J_kS_F$ for $k=1,2$. Since $J_k\subseteq J_k:f$, we have $J_kS_F\subseteq(J_k:f)S_F$. Conversely, if $g\in J_k:f$, then $g=f^{-1}(fg)$ with $fg\in J_k$, so $g\in J_kS_F$. Hence, for every $F\supseteq Z({\mathbf c})$ and $k=1,2$,
\[
\x^{{\mathbf c}_+}\in(J_k:f)S_F\iff \x^{{\mathbf c}_+}\in J_kS_F .
\]
Thus $(J_1:f)/(J_2:f)$ and $M$ have the same ${\mathbf c}$-active sets. By Lemma~\ref{lem:strand}, the degree-${\mathbf c}$ parts of their Čech complexes are the same complex, and so they have the same cohomology.
\end{proof}

\begin{example}
Take $J_1=S$, $J_2=(x_u^2x_v)$ and $f=x_u$. Then $J_2:f=(x_ux_v)$ and $J_2+(f)=(x_u)$, and the lemma gives the exact sequence $0\to S/(x_ux_v)(-\mathbf e_u)\xrightarrow{\cdot x_u}S/(x_u^2x_v)\to S/(x_u)\to0$, where $\mathbf e_u$ is the unit vector at $u$.
\end{example}

\section{Weighted vectors and membership of powers}\label{sec:membership}

Determining when a monomial $x_1^{a_1}\cdots x_n^{a_n}$ is in a power $I(G)^t$ of the edge ideal $I(G)$ is a question regarding three parameters: the exponent vector $(a_1,\dots, a_n)$, the graph $G$, and the integer $t$. The goal of this section is to establish the exact equivalence using these three parameters, and to find an analog for symbolic powers.

Let $\Ba=(a_1,\ldots,a_n)\in \mathbb Z_{\geq 0}^n$ and denote $\x^{\Ba}=x_1^{a_1}\cdots x_n^{a_n}$. For $W\subseteq V(G)$, we define $\Ba(W)=\sum_{x_i\in W}a_i$. We call $a_i$ the \emph{weight} of the vertex $x_i$. A vertex $x_i$ is \emph{positive} if $a_i>0$. Let $V(G)^+=\{x_i:a_i>0\}$ be the set of positive vertices, and call the connected components of $G[V(G)^+]$ the \emph{positive components}; we identify each positive component with its vertex set.

\begin{example}\label{ex:poscomp}
Let $G$ be the graph given in Figure~\ref{figure 1} with $a_1=a_2=a_3=a_5=1$ and $a_4=0$. Then $V(G)^+=\{x_1,x_2,x_3,x_5\}$, and $G[V(G)^+]$ is the triangle along with the isolated vertex $x_5$. Note that $G$ is connected but $G[V(G)^+]$ is a disconnected graph with positive components $\{x_1,x_2,x_3\}$ and $\{x_5\}$.

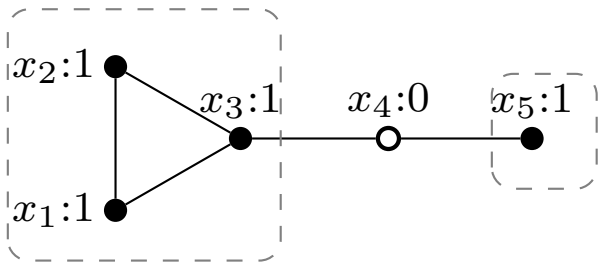
\begin{figure}[h!]
\centering
\begin{tikzpicture}[scale=0.95]
\node[vx,label={[lb]left:$x_1{:}1$}] (a) at (0,0) {};
\node[vx,label={[lb]left:$x_2{:}1$}] (b) at (0,1) {};
\node[vx,label={[lb]above:$x_3{:}1$}] (c) at (0.87,0.5) {};
\node[zx,label={[lb]above:$x_4{:}0$}] (d) at (1.9,0.5) {};
\node[vx,label={[lb]above:$x_5{:}1$}] (e) at (2.9,0.5) {};
\draw (a)--(b)--(c)--(a) (c)--(d)--(e);
\draw[dashed,rounded corners,gray] (-0.75,-0.35) rectangle (1.15,1.4);
\draw[dashed,rounded corners,gray] (2.62,0.15) rectangle (3.35,0.95);
\end{tikzpicture}
\caption{A graph with weights on its vertices, and its positive components.}
\label{figure 1}
\end{figure}
\end{example}

\begin{definition}
The weighted graph $\Ga$ has the same vertex set as $G$ with the edge set
\[ E(\Ga)=\{e\in E(G): e\subseteq V(G)^+\}.
\]
That is, the edges of $\Ga$ are exactly the edges of $G[V(G)^+]$.
\end{definition}

For $X\subseteq V(G)$, we write $\Ba|_X\in\mathbb Z_{\geq0}^{|X|}$ for the restriction of $\Ba$ to $X$, and for a subgraph $H$ of $G$, we write $\Ba|_H=\Ba|_{V(H)}$. For an induced subgraph $H$ of $G$, we always use the vector $\Ba|_H$, and write $H_{\Ba}$ for the corresponding weighted graph.

Let $M=\ms{e_1,\ldots,e_t}$ be a multiset of edges in $\Ga$. Let $V(M)$ denote the set of all vertices appearing in the edges of $M$. Then for each vertex $x\in V(M)$, we define $M_x=|\{i: x\in e_i \text{ and }e_i\in M\}|$, and we put $M_x=0$ for $x\notin V(M)$. Moreover, we use the notation $\prod_{e\in M}\x_e:=\prod_{i=1}^t \x_{e_i}$, where each edge is included in the product as many times as it occurs in the multiset $M$. Thus
\begin{equation}\label{eq:Mexp}
\prod_{e\in M}\x_e=\prod_{i=1}^n x_i^{M_{x_i}} .
\end{equation}

\begin{definition} A multiset of edges $M$ in $\Ga$ is called an \emph{$\Ba$-weighted matching} of $\Ga$ if
\[
M_{x_i}\le a_i
\]
for every $x_i\in V(M)$. The maximum cardinality of an $\Ba$-weighted matching of $\Ga$ is called the \emph{$\Ba$-weighted matching number} of $\Ga$ and is denoted by $\nu_{\Ba}(G)$. That is,
\[
\nu_{\Ba}(G)=\max\{|M|: M\text{ is an $\Ba$-weighted matching of }\Ga\}.
\]
When the vector $\Ba$ is clear from the context, we simply call $M$ a weighted matching of $\Ga$ and $\nu_{\Ba}(G)$ the \emph{weighted matching number} of $\Ga$. For an induced subgraph $H$ of $G$, $\nu_{\Ba}(H)$ denotes the weighted matching number of $H_{\Ba}$, and for $X\subseteq V(G)$ we write $\nu_{\Ba}(X)=\nu_{\Ba}(G[X])$.
\end{definition}

\noindent 

\begin{remark}
Every sub-multiset of a weighted matching is again a weighted matching. Hence, if $\nu_{\Ba}(G)\ge t$, then $\Ga$ has a weighted matching of cardinality exactly $t$. Moreover, if $\Ba=(1,\ldots,1)$, then $\nu_{\Ba}(G)$ is the matching number of $G$. Indeed, in this case, $E(\Ga)=E(G)$.
\end{remark}

The next result presents exactly how weighted matchings and membership of powers of edge ideals are related. 

\begin{lemma}[{\cite[Lemma 1.2]{LamTrung}}]\label{lemma:2.5}
Let $\Ba\in\mathbb Z_{\geq 0}^n$ and $t\ge1$. Then $\x^{\Ba}\in I(G)^t$ if and only if $\nu_{\Ba}(G)\ge t$.
\end{lemma}

Next we investigate the membership of symbolic powers of edge ideals, which will rely on the concept of weighted vertex covers.

\begin{definition}
A subset $C\subseteq V(G)$ is called an \emph{$\Ba$-weighted vertex cover} of $\Ga$ if
for every edge $\{x_i,x_j\}\in E(\Ga)$, we have
$x_i\in C$ or $x_j\in C$. The minimum of $\sum_{x_i\in C}a_i$, where $C$ ranges over
all weighted vertex covers of $\Ga$, is called the \emph{$\Ba$-weighted vertex cover number}
of $\Ga$, and is denoted by $\tau_{\Ba}(G)$. 

When the vector $\Ba$ is clear from the context, we simply call $C$ a weighted vertex cover of $\Ga$, and $\tau_{\Ba}(G)$  as the weighted vertex cover number of $\Ga$. For an induced subgraph $H$ of $G$, $\tau_{\Ba}(H)$ denotes the weighted vertex cover number of $H_{\Ba}$, and for $X\subseteq V(G)$ we write $\tau_{\Ba}(X)=\tau_{\Ba}(G[X])$.

\end{definition}

\begin{remark}
      Since $E(\Ga)\subseteq E(G)$, every vertex cover of $G$ is a weighted vertex cover of $\Ga$, for any vector $\Ba$ of nonnegative integers. Moreover, if $\Ba=(a_1,\ldots,a_n)$ and $\Bb=(b_1,\ldots,b_n)$ are two vectors such that $a_i\ge b_i\ge 0$ for each $i\in [n]$, then $E(G_{\Bb})\subseteq E(\Ga)$. Thus, each $\Ba$-weighted vertex cover $C$ of $\Ga$ is also a $\Bb$-weighted vertex cover of $G_{\Bb}$ and consequently, $\tau_{\Ba}(G)\ge \tau_{\Bb}(G)$. Moreover, if $\Ba=(1,\ldots,1)$, then $\tau_{\Ba}(G)$ is the well-known \emph{vertex cover number} of $G$.
\end{remark}

The following lemma directly follows from \cite[Proposition 1.5]{HaTrung}.

\begin{lemma}\label{lemma:2.9}
Let $\Ba\in\mathbb Z_{\geq 0}^n$ and $t\ge1$. Then $\x^{\Ba}\in I(G)^{(t)}$ if and only if $\tau_{\Ba}(G)\ge t$.
\end{lemma}

\begin{example}\label{ex:nutau}
Let $G$ be the graph of Figure~\ref{figure 1}, now with $a_1=a_2=2$, $a_3=1$, $a_4=3$ and $a_5=0$. Then $V(G)^+=\{x_1,x_2,x_3,x_4\}$ and
\[
E(\Ga)=\bigl\{\{x_1,x_2\},\{x_1,x_3\},\{x_2,x_3\},\{x_3,x_4\}\bigr\};
\]
the edge $\{x_4,x_5\}$ is dropped because $a_5=0$.

\emph{$\nu_{\Ba}(G)=3$.} The multiset $M=\ms{\{x_1,x_2\},\{x_1,x_2\},\{x_3,x_4\}}$ has $M_{x_1}=M_{x_2}=2$ and $M_{x_3}=M_{x_4}=1$, so it is a weighted matching of $\Ga$ with $|M|=3$. Conversely, let $M$ be a weighted matching of $\Ga$, and let $k$ be the number of copies of $\{x_3,x_4\}$ in $M$. Then $k\le M_{x_3}\le a_3=1$, and the other $|M|-k$ edges of $M$ lie in the triangle on $x_1,x_2,x_3$. Each of them contributes $2$ to $M_{x_1}+M_{x_2}+M_{x_3}$, and each copy of $\{x_3,x_4\}$ contributes $1$, so
\[
2(|M|-k)+k\ \le\ M_{x_1}+M_{x_2}+M_{x_3}\ \le\ a_1+a_2+a_3=5 .
\]
Hence $|M|\le(5+k)/2\le3$.

\emph{$\tau_{\Ba}(G)=3$.} The set $C=\{x_1,x_3\}$ meets every edge of $\Ga$ and $a_1+a_3=3$. Conversely, a weighted vertex cover of $\Ga$ must contain at least two of $x_1,x_2,x_3$ to cover the triangle, and any two of them have total weight at least $3$.

By Lemmas~\ref{lemma:2.5} and~\ref{lemma:2.9}, the monomial $\x^{\Ba}=x_1^2x_2^2x_3x_4^3$ therefore lies in $I(G)^3$ and in $I(G)\sym{3}$, but not in $I(G)\sym{4}$, and hence not in $I(G)^4$. Indeed, $\x^{\Ba}=(x_1x_2)^2(x_3x_4)\cdot x_4^2$.
\end{example}

\begin{remark}\label{rem:nutau}
From the above definitions, one can easily verify that $\nu_{\Ba}(G)\le\tau_{\Ba}(G)$ and the largest weight $\Ba(X)$ of an independent set $X$ of $G$ equals $|\Ba|-\tau_{\Ba}(G)$.
\end{remark}

The parallelization operation below turns $\nu_{\Ba}(G)$ and $\tau_{\Ba}(G)$ into the matching number and the vertex cover number of a graph, so that classical results on matchings apply.

\begin{definition}[{\cite{LamTrung}}]\label{def:clone}
The \emph{parallelization} $G^{\mathbf a}$ of $(G,{\mathbf a})$ is defined as follows. Each positive vertex $x_i$ is replaced by $a_i$ pairwise non-adjacent vertices $x_i^{(1)},\ldots,x_i^{(a_i)}$, called the \emph{twins} of $x_i$, and two vertices $x_i^{(s)}$ and $x_j^{(s')}$ are adjacent exactly when $\{x_i,x_j\}\in E(G)$. Note that vertices with weight zero are not in $G^{\mathbf a}$. The parallelization $G^{\mathbf a}$ is a simple graph without weights. It should not be confused with the weighted graph $\Ga$, which has vertex set $V(G)$ and keeps one copy of each vertex. 
\end{definition}

\begin{example}\label{ex:clone}
Let $G$ be the triangle on $x_1,x_2,x_3$ shown in Figure~\ref{fig:clone}, with $a_1=2$ and $a_2=a_3=1$. Its parallelization $G^{\mathbf a}$ has the four vertices $x_1^{(1)},x_1^{(2)},x_2^{(1)},x_3^{(1)}$ and the five edges
\[
\{x_1^{(1)},x_2^{(1)}\},\quad \{x_1^{(1)},x_3^{(1)}\},\quad \{x_1^{(2)},x_2^{(1)}\},\quad \{x_1^{(2)},x_3^{(1)}\},\quad \{x_2^{(1)},x_3^{(1)}\} .
\]
The matching $\bigl\{\{x_1^{(1)},x_2^{(1)}\},\,\{x_1^{(2)},x_3^{(1)}\}\bigr\}$ shows that the matching number of $G^{\mathbf a}$ is $2$, since $G^{\mathbf a}$ has only four vertices; this matching corresponds to the weighted matching $\ms{\{x_1,x_2\},\{x_1,x_3\}}$ of $\Ga$, and $\nu_{\Ba}(G)=2$. The set $\{x_2^{(1)},x_3^{(1)}\}$ is a vertex cover of $G^{\mathbf a}$ of size $2$, corresponding to the weighted vertex cover $\{x_2,x_3\}$ of weight $2$, and $\tau_{\Ba}(G)=2$. A vertex cover of $G^{\mathbf a}$ that contains a twin of $x_1$ but misses $x_2^{(1)}$ or $x_3^{(1)}$ must contain both twins of $x_1$, so it has size at least $3$, matching the fact that a weighted vertex cover containing $x_1$ has weight at least $3$.

\begin{figure}[h!]
\centering
\begin{tikzpicture}[scale=0.95]
\node[vx,label={[lb]above:$x_1{:}2$}] (a) at (0.5,0.87) {}; \node[vx,label={[lb]left:$x_2{:}1$}] (b) at (0,0) {};
\node[vx,label={[lb]right:$x_3{:}1$}] (c) at (1,0) {}; \draw (a)--(b)--(c)--(a);
\draw[-{Stealth},gray] (1.75,0.4)--(2.45,0.4);
\node[vx,label={[lb]above:$x_1^{(1)}$}] (a1) at (3.05,0.95) {}; \node[vx,label={[lb]above:$x_1^{(2)}$}] (a2) at (4.05,0.95) {};
\node[vx,label={[lb]below:$x_2^{(1)}$}] (b1) at (3.05,-0.05) {}; \node[vx,label={[lb]below:$x_3^{(1)}$}] (c1) at (4.05,-0.05) {};
\draw (a1)--(b1) (a1)--(c1) (a2)--(b1) (a2)--(c1) (b1)--(c1);
\end{tikzpicture}
\caption{A graph $G$ and its parallelization.}
\label{fig:clone}
\end{figure}
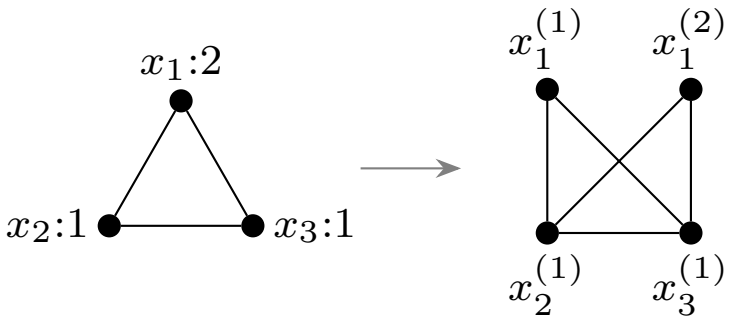
\end{example}

\begin{lemma}\cite[(78.7), (78.6), Cor.~21.1a]{Schrijver}\label{lem:clone}
Let $G^{\mathbf a}$ be the parallelization of $(G,\Ba)$. Then
\begin{enumerate}
    \item the matching number of $G^{\mathbf a}$ is $\nu_{\mathbf a}(G)$;
    \item the smallest size of a vertex cover of $G^{\mathbf a}$ is $\tau_{\mathbf a}(G)$;
    \item if $G[V(G)^+]$ is bipartite, then $\nu_{\mathbf a}(G)=\tau_{\mathbf a}(G)$.
\end{enumerate}
\end{lemma}

\begin{remark}[Additivity]\label{rem:additive}
Suppose $V(G)=V_1\sqcup V_2$ and no edge of $\Ga$ joins $V_1$ to $V_2$. Then $\nu_{\Ba}(G)=\nu_{\Ba}(G[V_1])+\nu_{\Ba}(G[V_2])$ and $\tau_{\Ba}(G)=\tau_{\Ba}(G[V_1])+\tau_{\Ba}(G[V_2])$. Indeed, a weighted matching of $\Ga$ is the disjoint union of its edges inside $V_1$ and its edges inside $V_2$, which are weighted matchings of the two parts, and conversely the union of weighted matchings of the two parts is a weighted matching of $\Ga$; similarly, $C$ is a weighted vertex cover of $\Ga$ exactly when $C\cap V_1$ and $C\cap V_2$ are weighted vertex covers of the two parts. In particular, $\nu_{\Ba}$ and $\tau_{\Ba}$ are additive over positive components. Zero-weight vertices cannot be ignored below, since for an independent set $F$ containing zero-weight vertices the set $N[F]$ may contain positive vertices.
\end{remark}

\subsection{Membership after inverting variables} The membership of a monomial in a localization of a monomial ideal is the localization description of Takayama's degree complexes \cite[Lemma 1.2]{MT}, and for ordinary powers of edge ideals see also \cite[Lemma 2.16]{MV}. We use repeatedly the following observation: for a monomial ideal $J$, a monomial $\x^{\Ba}$ and a vertex set $F$,
\begin{equation}\label{eq:localize}
\x^{\Ba}\in JS_F\iff \Bigl(\prod_{x_i\in F}x_i^{b_i}\Bigr)\x^{\Ba}\in J\ \text{ for some nonnegative integers } b_i .
\end{equation}

The next lemma describes when $\x^{\Ba}$ lies in the localizations $I(G)^tS_F$ and $I(G)\sym{t}S_F$.

\begin{lemma}\label{lem:degreecomplex}
Let $\Ba\in\mathbb Z_{\geq 0}^n$, $t\ge1$ and $F\subseteq V(G)$. If $F$ is not independent, then $I(G)^tS_F=I(G)\sym{t}S_F=S_F$. If $F$ is independent, then
\begin{align}
\x^{\mathbf a}\in I(G)^tS_F &\iff {\mathbf a}(N(F))+\nu_{\mathbf a}(G\setminus N[F])\ge t,\label{eq:Do}\\
\x^{\mathbf a}\in I(G)\sym{t}S_F &\iff {\mathbf a}(N(F))+\tau_{\mathbf a}(G\setminus N[F])\ge t.\label{eq:Ds}
\end{align}
\end{lemma}
\begin{proof}
First, we consider the case when $F$ is not an independent set. In this case, there exist $x_i,x_j\in F$ such that $\{x_i,x_j\}\in E(G)$. Observe that $1=\frac{(x_ix_j)^t}{(x_ix_j)^t}\in I(G)^tS_F\subseteq I(G)\sym{t}S_F$. Hence, $I(G)^tS_F=I(G)\sym{t}S_F=S_F$. From now onward, we take $F$ to be an independent set. Without loss of generality, we may assume $F=\{x_1,\ldots,x_r\}$, $N(F)=\{x_{r+1},\ldots,x_s\}$, and $V(G\setminus N[F])=\{x_{s+1},\ldots,x_n\}$.

We first prove that if ${\mathbf a}(N(F))+\nu_{\mathbf a}(G\setminus N[F])\ge t$, then $\x^{\mathbf a}\in I(G)^tS_F$. To this end, we put $\alpha={\mathbf a}(N(F))=\sum_{i=r+1}^sa_i$ and $\beta=\nu_{\mathbf a}(G\setminus N[F])$, so that $\alpha+\beta\ge t$. Choose nonnegative integers $\alpha_1\le \alpha$ and $\beta_1\le \beta$ such that $\alpha_1+\beta_1=t$. For each $i\in \{r+1,\ldots,s\}$, choose nonnegative integers $a_i'\le a_i$ such that $\sum_{i=r+1}^sa_i'=\alpha_1$. Now for each $i\in \{r+1,\ldots,s\}$, let $y_i\in F$ be a vertex such that $e_i=\{x_i,y_i\}\in E(G)$; it exists because $x_i\in N(F)$. Let $M'=\ms{\underbrace{e_{r+1},\ldots,e_{r+1}}_{a'_{r+1}},
\ldots,
\underbrace{e_s,\ldots,e_s}_{a'_s}}$, a multiset of edges of $G$. Also, let $M=\ms{f_1,\ldots,f_{\beta_1}}$ be an $\Ba$-weighted matching of $(G\setminus N[F])_{\Ba}$ of cardinality $\beta_1$; it exists because $\beta_1\le\beta$. Thus $M_{x_i}\le a_i$ for each $i\in \{s+1,\ldots,n\}$. Let us define
\begin{align*}
m'&=\prod_{\substack{x_i\in F\\M'_{x_i}>a_i}}
x_i^{M'_{x_i}-a_i},\\
m&=
\left(\prod_{\substack{x_i\in F\\M'_{x_i}\le a_i}}
x_i^{a_i-M'_{x_i}}\right)
\left(\prod_{i=r+1}^{s}x_i^{a_i-a_i'}\right)
\left(\prod_{i=s+1}^{n}x_i^{a_i-M_{x_i}}\right).
\end{align*}
Comparing the exponents of each variable, we see that
\[
m'\x^{\Ba}
=
m\left(\prod_{i=r+1}^{s}\x_{e_i}^{a_i'}\right)
\left(\prod_{f\in M}\x_f\right)
\in I(G)^{\alpha_1+\beta_1}=I(G)^t.
\]
Since $m'$ is a product of variables from $F$, it is a unit in $S_F$. Thus, $\x^{\mathbf a}\in I(G)^tS_F$.

Conversely, let $\x^{\mathbf a}\in I(G)^tS_F$. Then, by \eqref{eq:localize}, there exist nonnegative integers $b_1,\ldots,b_r$ such that
\begin{equation}\label{eq:2.3}
\left(\prod_{i=1}^rx_i^{b_i}\right)\x^{\Ba}\in I(G)^t.
\end{equation}
Let $\Bb=(b_1,\ldots,b_r,\underbrace{0,\ldots,0}_{n-r})$. Then by \eqref{eq:2.3}, $\x^{\Ba+\Bb}\in I(G)^t$, and hence by Lemma~\ref{lemma:2.5}, $\nu_{\Ba+\Bb}(G)\ge t$. So there is an $(\Ba+\Bb)$-weighted matching $M$ of $G_{\Ba+\Bb}$ with $|M|=t$. Then for each $x_i\in V(M)$, we have
\[
M_{x_i}\le a_i+b_i.
\]
We can write $M$ as a disjoint union of two sub-multisets $M_1$ and $M_2$ such that $M_1$ consists of the edges with at least one endpoint in the set $N[F]$ and $M_2$ consists of the edges of $G\setminus N[F]$. If $|M_1|=\alpha$ and $|M_2|=\beta$, then we have $\alpha+\beta=t$. Observe that for each $x_i\in V(M_2)$, we have $x_i\notin F$, so $b_i=0$ and \[(M_2)_{x_i}\le M_{x_i}\le a_i.
\]
In particular $a_i>0$ for $x_i\in V(M_2)$, so the edges of $M_2$ lie in $(G\setminus N[F])_{\Ba}$. Thus, $M_2$ is an $\Ba$-weighted matching of $(G\setminus N[F])_{\Ba}$. Consequently, $\nu_{\mathbf a}(G\setminus N[F])\ge\beta$. Next, we consider the edges in $M_1$. Since $F$ is an independent set, an edge with an endpoint in $F$ has its other endpoint in $N(F)$. Hence, for each $e\in M_1$, at least one endpoint of $e$ is in $N(F)$. An edge $e\in M_1$ is said to be of \emph{type-1} if exactly one of its endpoints belongs to $N(F)$, and of \emph{type-2} otherwise. Define a function $\phi: M_1\rightarrow N(F)$ as follows:
\[
\phi(e)=\begin{cases}
    x_i&\text{ if }e=\{x_i,x_j\}\text{ is of type-1 and }x_i\in N(F),\\
    x_i&\text{ if }e=\{x_i,x_j\}\text{ is of type-2} \text{ and }i<j.
\end{cases}
\]
Now, for each $x_i\in N(F)$, we define $\lambda_{x_i}=|\{e\in M_1: \phi(e)=x_i\}|$. Since $\phi(e)\in e$ and $x_i\notin F$, we have $\lambda_{x_i}\le (M_1)_{x_i}\le M_{x_i}\le a_i+b_i=a_i$, and $\sum_{x_i\in N(F)}\lambda_{x_i}=|M_1|=\alpha$. Thus, $\Ba(N(F))=\sum_{x_i\in N(F)}a_i\ge \sum_{x_i\in N(F)}\lambda_{x_i}=\alpha$. Therefore, $\Ba(N(F))+\nu_{\mathbf a}(G\setminus N[F])\ge \alpha+\beta=t$, and this completes the proof of \eqref{eq:Do}.

To prove \eqref{eq:Ds}, we first show that if ${\mathbf a}(N(F))+\tau_{\mathbf a}(G\setminus N[F])\ge t$, then $\x^{\mathbf a}\in I(G)\sym{t}S_F$. Let $C$ be a minimal vertex cover of $G$. We show that $\x_F^{\,t}\,\x^{\Ba}\in P_C^t$; since $C$ is arbitrary and $\x_F^{\,t}$ is a unit of $S_F$, this gives $\x^{\Ba}\in I(G)\sym{t}S_F$. We can write $C=C_1\sqcup C_2$, where
\[
C_1=C\cap N[F] \text{ and } C_2=C\cap V(G\setminus N[F]).
\]
Observe that $C_2$ is a vertex cover of $G\setminus N[F]$, hence a weighted vertex cover of $(G\setminus N[F])_{\Ba}$, so $\sum_{x_i\in C_2}a_i\ge\tau_{\mathbf a}(G\setminus N[F])$.

\emph{Case $C_1\cap F=\emptyset$.} For each $x_i\in N(F)$, choose $y\in F$ with $\{x_i,y\}\in E(G)$; since $y\notin C$, we must have $x_i\in C$. Hence $C_1\cap N(F)=N(F)$, and
\[
\sum_{x_i\in C}a_i\ \ge\ \sum_{x_i\in N(F)}a_i+\sum_{x_i\in C_2}a_i\ \ge\ \Ba(N(F))+\tau_{\mathbf a}(G\setminus N[F])\ \ge\ t .
\]
By Lemma~\ref{lem:symmember}, $\x^{\Ba}\in P_C^t$, and therefore $\x_F^{\,t}\,\x^{\Ba}\in P_C^t$.

\emph{Case $C_1\cap F\neq\emptyset$.} Without loss of generality, $x_1\in C_1\cap F$. The exponent of $x_1$ in $\x_F^{\,t}\x^{\Ba}$ is $a_1+t\ge t$, so the exponents of $\x_F^{\,t}\x^{\Ba}$ on $C$ add up to at least $t$, and $\x_F^{\,t}\x^{\Ba}\in P_C^t$ by Lemma~\ref{lem:symmember}.

In both cases $\x_F^{\,t}\x^{\Ba}\in P_C^t$. Since this holds for every minimal vertex cover $C$ of $G$, we get $\x_F^{\,t}\x^{\Ba}\in I(G)^{(t)}$, and hence $\x^{\Ba}\in I(G)^{(t)}S_F$.

Conversely, let $\x^{\Ba}\in I(G)^{(t)}S_F$. Then, by \eqref{eq:localize}, there exist nonnegative integers $b_1,\ldots,b_r$ such that
\begin{equation}\label{eq:2.4}
\left(\prod_{i=1}^rx_i^{b_i}\right)\x^{\Ba}\in I(G)^{(t)}.
\end{equation}
Let $\Bb=(b_1,\ldots,b_r,\underbrace{0,\ldots,0}_{n-r})$. Then by \eqref{eq:2.4}, $\x^{\Ba+\Bb}\in I(G)^{(t)}$, and hence by Lemma~\ref{lemma:2.9}, $\tau_{\Ba+\Bb}(G)\ge t$. Let $C$ be an $\Ba$-weighted vertex cover of $(G\setminus N[F])_{\Ba}$. To conclude the proof, it is enough to show that $\Ba(N(F))+\sum_{x_i\in C}a_i\ge t$. We claim that $C\cup N(F)$ is an $(\Ba+\Bb)$-weighted vertex cover of $G_{\Ba+\Bb}$. Let $\{x_i,x_j\}\in E(G_{\Ba+\Bb})$. If the edge has an endpoint in $N(F)$, it is covered. If it has an endpoint in $F$, its other endpoint lies in $N(F)$, since $F$ is independent. Otherwise both endpoints lie in $V(G\setminus N[F])$, where $b_i=b_j=0$; then $a_i,a_j>0$, so $\{x_i,x_j\}\in E((G\setminus N[F])_{\Ba})$, and it is covered by $C$. This proves the claim. Therefore,
\[
\sum_{x_i\in C\cup N(F)}(a_i+b_i)\ge\tau_{\Ba+\Bb}(G)\ge t.
\]
Since $C\cup N(F)$ is disjoint from $F$, we have $b_i=0$
for every $x_i\in C\cup N(F)$. Hence, $\Ba(N(F))+\sum_{x_i\in C}a_i\ge t$, as required, and this completes the proof of the lemma.
\end{proof}

\begin{example}
On the path $f-w-u$ with $a_f=0$, $a_w=2$, $a_u=1$ and $F=\{f\}$, we have ${\mathbf a}(N(F))=a_w=2$ and $G\setminus N[F]$ is the single vertex $u$; Lemma~\ref{lem:degreecomplex} gives $\x^{\mathbf a}=x_w^2x_u\in I(G)^2S_F$, and indeed $x_f^2x_w^2x_u=(x_fx_w)^2x_u\in I(G)^2$.
\end{example}

\begin{definition}\label{def:active}
Fix $t\ge1$ and ${\mathbf a}\in\mathbb Z_{\geq 0}^{|V(G)|}$. A set $F$ is \emph{active} (at ${\mathbf a}$, for $D_t(G)$) if $\x^{\mathbf a}\in I(G)\sym{t}S_F$ but $\x^{\mathbf a}\notin I(G)^tS_F$. By Lemma~\ref{lem:degreecomplex}, $F$ is active exactly when $F$ is independent and
\[
{\mathbf a}(N(F))+\nu_{\mathbf a}(G\setminus N[F])\ <\ t\ \le\ {\mathbf a}(N(F))+\tau_{\mathbf a}(G\setminus N[F]).
\]
\end{definition}

\noindent The active sets are the faces of the relative degree complex of Hà and Minh \cite{HaMinh} that are not faces of the smaller complex; degree complexes of ordinary and symbolic powers of edge ideals are analyzed in \cite{MNPTV,MV}.

\begin{example}\label{ex:active}
    Let $G$ be a triangle with vertices $u,v,w$, all weights $1$, and let $t=2$. For $F=\emptyset$: $\nu_{\mathbf a}=1<2\le2=\tau_{\mathbf a}$, so $\emptyset$ is active. For $F=\{u\}$: ${\mathbf a}(N(\{u\}))=2\ge2$, so $\x^{\mathbf a}\in I(G)^2S_F$ and $\{u\}$ is not active; the same holds for every nonempty $F$. So $\emptyset$ is the only active set.
\end{example}

By Lemma~\ref{lem:strand} with $J_1=I(G)\sym{t}$ and $J_2=I(G)^t$, for ${\mathbf a}\ge0$ the space $H^i_{\mathfrak m}(D_t(G))_{\mathbf a}$ is the cohomology in position $i$ of the complex whose basis is the active sets, the set $F$ sitting in position $|F|$. By \eqref{eq:reg}, Theorem~\ref{thm:main} in nonnegative degrees is the statement
\begin{equation}\label{eq:target}
H^i_{\mathfrak m}(D_t(G))_{\mathbf a}=0\qquad\text{whenever } {\mathbf a}\ge0 \text{ and } |{\mathbf a}|+i>B_t(G).
\end{equation}

\subsection{Modding out powers of variables}\label{sec:Q}

To prove \eqref{eq:target} in a degree ${\mathbf a}\ge0$, we remove from the active sets all sets meeting a chosen vertex set $W$, without changing the graph. Adding $x_w^{a_w+1}$, $w\in W$, to both ideals does exactly this.

For ${\mathbf a}\in\mathbb Z_{\geq 0}^{|V(G)|}$ and $W\subseteq V(G)$ put
\[
Q_W=(x_w^{a_w+1}:w\in W),\qquad D^W=\frac{I(G)\sym{t}+Q_W}{I(G)^t+Q_W}.
\]
($Q_W$ depends on ${\mathbf a}$, which will always be fixed.)

\begin{lemma}\label{lem:Q}
Fix $t\ge1$, ${\mathbf a}\in\mathbb Z_{\geq 0}^{|V(G)|}$ and $W\subseteq V(G)$, and let $Q_W$ and $D^W$ be as above. Let $J$ be a monomial ideal and $F$ a vertex set. If $F\cap W\neq\emptyset$ then $(J+Q_W)S_F=S_F$. If $F\cap W=\emptyset$ then $\x^{\mathbf a}\in(J+Q_W)S_F$ if and only if $\x^{\mathbf a}\in JS_F$. Consequently the sets active at ${\mathbf a}$ for $D^W$ are exactly the active sets (Definition~\ref{def:active}) disjoint from $W$.
\end{lemma}

\begin{proof}
Suppose first that $F\cap W\neq\emptyset$, say $x_j\in F\cap W$. Then the generator $x_j^{a_j+1}$ of $Q_W$ is a unit of $S_F$, and hence $(J+Q_W)S_F=S_F$.

Now suppose $F\cap W=\emptyset$. Since $J\subseteq J+Q_W$, if $\x^{\mathbf a}\in JS_F$, then $\x^{\mathbf a}\in(J+Q_W)S_F$. Conversely, suppose $\x^{\mathbf a}\in(J+Q_W)S_F$. By \eqref{eq:localize}, there is a monomial $u=\prod_{x_i\in F}x_i^{b_i}$ such that $u\,\x^{\mathbf a}\in J+Q_W$. Since $J+Q_W$ is a monomial ideal, $u\,\x^{\mathbf a}$ is divisible by a monomial generator of $J$ or by $x_j^{a_j+1}$ for some $x_j\in W$. The second case is impossible: since $x_j\notin F$, the exponent of $x_j$ in $u\,\x^{\mathbf a}$ is $a_j<a_j+1$. Hence $u\,\x^{\mathbf a}$ is divisible by a generator of $J$, so $u\,\x^{\mathbf a}\in J$ and $\x^{\mathbf a}\in JS_F$ by \eqref{eq:localize}.

Finally, apply this with $J=I(G)\sym{t}$ and $J=I(G)^t$. If $F\cap W\neq\emptyset$, both localized ideals of $D^W$ are $S_F$, so $\x^{\mathbf a}$ lies in both and $F$ is not active for $D^W$. If $F\cap W=\emptyset$, membership of $\x^{\mathbf a}$ in the two localized ideals is the same as for $D_t(G)$, so $F$ is active for $D^W$ if and only if it is active in the sense of Definition~\ref{def:active}.
\end{proof}

\begin{remark}\label{rem:deletion}
By Lemma~\ref{lem:Q}, no set meeting $W$ is active for $D^W$, while for sets disjoint from $W$ membership is tested in all of $G$ with the full vector ${\mathbf a}$. In general $D^W$ is not related to the graph $G\setminus W$.
\end{remark}

\subsection{Inverting an independent set}
The next lemma reduces degrees with a negative coordinate to the graph $G\setminus N[Z]$ and a smaller power.

\begin{lemma}\label{lem:links}
Let $t\ge1$, let ${\mathbf c}\in\mathbb Z^{|V(G)|}$ with nonempty negative set $Z=Z({\mathbf c})$, and put ${\mathbf a}={\mathbf c}_+$. If $Z$ is not independent, then $H^i_{\mathfrak m}(D_t(G))_{\mathbf c}=0$ for all $i$. Otherwise let $\ell=t-{\mathbf a}(N(Z))$ and $H=G\setminus N[Z]$. If $\ell\le0$, then $H^i_{\mathfrak m}(D_t(G))_{\mathbf c}=0$ for all $i$. If $\ell\ge1$, then for every $i$
\[
\dim_\Bbbk H^i_{\mathfrak m}(D_t(G))_{\mathbf c}=\dim_\Bbbk H^{i-|Z|}_{\mathfrak m_H}(D_\ell(H))_{{\mathbf a}|_H},
\]
where $D_\ell(H)$ is regarded over the polynomial ring of $H$ with maximal ideal $\mathfrak m_H$.
\end{lemma}

\begin{proof}
\emph{Step 1: active sets are independent.} Let $F$ be a ${\mathbf c}$-active set for $D_t(G)$. By definition, $Z\subseteq F$, $\x^{\mathbf a}\in I(G)\sym{t}S_F$ and $\x^{\mathbf a}\notin I(G)^tS_F$. If $F$ were not independent, then $I(G)^tS_F=S_F$ by Lemma~\ref{lem:degreecomplex}, a contradiction. So $F$ is independent and contains $Z$. In particular, if $Z$ is not independent, then there are no ${\mathbf c}$-active sets, and Lemma~\ref{lem:strand} gives $H^i_{\mathfrak m}(D_t(G))_{\mathbf c}=0$ for all $i$. From now on, let $Z$ be independent.

\emph{Step 2: the neighborhood of $F$.} Let $F\supseteq Z$ be independent, and let $F'=F\setminus Z$. We claim:
\begin{enumerate}
\item[(i)] $F'\subseteq V(H)$;
\item[(ii)] $N(F)=N(Z)\sqcup N_H(F')$, where $N_H(F')$ is the set of vertices of $H$ outside $F'$ adjacent to $F'$;
\item[(iii)] $G\setminus N[F]=H\setminus N_H[F']$.
\end{enumerate}
For (i): $F'\cap Z=\emptyset$, and if $x_j\in F'\cap N(Z)$, then $x_j$ would be adjacent to a vertex of $Z\subseteq F$, contradicting the independence of $F$. So $F'\subseteq V(G)\setminus N[Z]=V(H)$.

For (ii): let $x_j\in N(Z)$. Then $x_j$ is adjacent to a vertex of $Z\subseteq F$, and $x_j\notin F$ because $F$ is independent; so $x_j\in N(F)$. Let $x_j\in N_H(F')$. Then $x_j$ is adjacent to a vertex of $F'\subseteq F$, and $x_j\notin F$ because $x_j\notin F'$ and $x_j\in V(H)$ is not in $Z$; so $x_j\in N(F)$. Conversely, let $x_j\in N(F)$, adjacent to $x_l\in F$. If $x_l\in Z$, then $x_j\in N(Z)$. If $x_l\in F'$, then either $x_j\in N[Z]$, in which case $x_j\in N(Z)$ because $x_j\notin F\supseteq Z$, or $x_j\in V(H)$, in which case $x_j\in N_H(F')$. Finally, $N(Z)\cap N_H(F')=\emptyset$ since $N_H(F')\subseteq V(H)$.

For (iii): by (ii), $N[F]=Z\sqcup F'\sqcup N(Z)\sqcup N_H(F')=N[Z]\sqcup N_H[F']$, so $V(G)\setminus N[F]=V(H)\setminus N_H[F']$. Both graphs in (iii) are induced subgraphs of $G$ on this vertex set, so they are~equal.

By (ii), $\Ba(N(F))=\Ba(N(Z))+\Ba(N_H(F'))$. Hence, by Lemma~\ref{lem:degreecomplex} and (iii),
\begin{equation}\label{eq:linkord}
\x^{\mathbf a}\in I(G)^tS_F\iff {\mathbf a}(N_H(F'))+\nu_{\mathbf a}(H\setminus N_H[F'])\ge t-\Ba(N(Z))=\ell,
\end{equation}
and similarly
\begin{equation}\label{eq:linksym}
\x^{\mathbf a}\in I(G)\sym{t}S_F\iff {\mathbf a}(N_H(F'))+\tau_{\mathbf a}(H\setminus N_H[F'])\ge \ell .
\end{equation}

\emph{Step 3: the case $\ell\le0$.} The left-hand side of the inequality in \eqref{eq:linkord} is nonnegative, so if $\ell\le 0$, then $\x^{\mathbf a}\in I(G)^tS_F$ for every independent $F\supseteq Z$. Together with Step~1, no set is ${\mathbf c}$-active, and Lemma~\ref{lem:strand} gives $H^i_{\mathfrak m}(D_t(G))_{\mathbf c}=0$ for all $i$.

\emph{Step 4: the case $\ell\ge1$.} Let $S'$ be the polynomial ring in the variables of $V(H)$, and let $F'\subseteq V(H)$. Since no vertex of $H$ is adjacent to $Z$, the set $Z\cup F'$ is independent in $G$ if and only if $F'$ is independent in $H$. If $F'$ is independent, then Lemma~\ref{lem:degreecomplex}, applied to $H$, the power $\ell$ and the vector $\Ba|_H$, together with \eqref{eq:linkord} and \eqref{eq:linksym} for $F=Z\cup F'$, gives
\[
\x^{\mathbf a}\in I(G)^tS_{Z\cup F'}\iff \x^{\Ba|_H}\in I(H)^\ell S'_{F'},\qquad
\x^{\mathbf a}\in I(G)\sym{t}S_{Z\cup F'}\iff \x^{\Ba|_H}\in I(H)\sym{\ell} S'_{F'} .
\]
If $F'$ is not independent, then all four localized ideals are unit ideals by Lemma~\ref{lem:degreecomplex}, so the equivalences hold as well. This is hypothesis~(2) of Corollary~\ref{cor:compare} with $V'=V(H)$, ${\mathbf c}'=\Ba|_H$, $J_1'=I(H)\sym{\ell}$ and $J_2'=I(H)^\ell$. Hypothesis~(1) holds by Step~1 and~(i): every ${\mathbf c}$-active set is of the form $Z\cup F'$ with $F'\subseteq V(H)$. Corollary~\ref{cor:compare} now gives the claimed equality of dimensions.
\end{proof}

\section{Regularity facts}\label{sec:deletion}

The computation of the regularity of (powers of) a monomial ideal $I$ can reduce to those of  ``smaller ideals'', if the minimal monomial generators of $I$ can be partitioned into two sets in disjoint sets of variables.

\begin{lemma}\label{fact:HNTT}
Let $I\subseteq A=\Bbbk[X]$ and $J\subseteq B=\Bbbk[Y]$ be nonzero proper monomial ideals in polynomial rings with disjoint sets of variables, and $R=\Bbbk[X,Y]$. Consider one of the following two cases:
\begin{enumerate}
\item (ordinary powers, \cite[Theorem 1.1(ii)]{NV}) $I_i=I^i$, $J_j=J^j$ and $Q_m=(I+J)^m$;
\item (symbolic powers, \cite[Theorem 5.11]{HNTT}) $I_i=I\sym{i}$, $J_j=J\sym{j}$ and $Q_m=(I+J)\sym{m}$.
\end{enumerate}
Then for every $m\ge1$,
\[
\reg R/Q_m=\max_{\substack{i\in[1,m-1]\\ j\in[1,m]}}\bigl\{\reg A/I_{m-i}+\reg B/J_i+1,\ \reg A/I_{m-j+1}+\reg B/J_j\bigr\}.
\]
\end{lemma}

\noindent As applications, we shall provide bounds for regularity in many situations, as preparations for later results.

\begin{lemma}\label{lem:reg}
Let $H$ be an induced subgraph of $G$ and $p\ge1$.
\begin{enumerate}
\item $\reg S/I(H)^p\le\reg S/I(G)^p$ and $\reg S/I(H)\sym{p}\le\reg S/I(G)\sym{p}$.
\item Let $K$ be a graph and $K\sqcup rK_2$ the disjoint union of $K$ with $r\ge0$ further disjoint edges. Then $\reg S/I(K\sqcup rK_2)^p\ge\reg S/I(K)^p+r$.
\item Let $t\ge1$ and ${\mathbf a}\in\mathbb Z_{\geq 0}^{|V(G)|}$. If $F$ is independent and $\ell=t-{\mathbf a}(N(F))\ge1$, then \[B_\ell(G\setminus N[F])\le B_t(G)-2{\mathbf a}(N(F)).\]
\end{enumerate}
\end{lemma}

\begin{proof}
    \begin{enumerate}
        \item Let $X=V(H)$. By \cite[Lemma~4.6 and Theorem~4.7]{CEM}, the monomials of $I(G)^p$ involving only variables of $X$ generate $I(H)^p$, and  the monomials of $I(G)\sym{p}$ involving only variables of $X$ generate $I(H)\sym{p}$. The result then follows from Lemma~\ref{fact:restriction}.
        \item If $r=0$ there is nothing to prove. Let $K'=rK_2$ with edges $\{y_1,z_1\},\ldots,\{y_r,z_r\}$, whose vertices are distinct from those of $K$.

\emph{Case 1: $K$ has an edge and $r\ge1$.} Apply Lemma~\ref{fact:HNTT}(1) with $I=I(K)$, $J=I(K')$ and $m=p$. Then $Q_p=(I(K)+I(K'))^p=I(K\sqcup K')^p$, and the term $\reg A/I_{m-j+1}+\reg B/J_j$ with $j=1$ gives
\[
\reg S/I(K\sqcup rK_2)^p\ \ge\ \reg S/I(K)^p+\reg S/I(rK_2)= \reg S/I(K)^p+r,
\]
as desired

\emph{Case 2: $K$ has no edge.} Then $\reg S/I(K)^p=\reg S=0$ and $I(K\sqcup rK_2)=I(rK_2)$. If $r=1$, then $\reg S/(y_1z_1)^p=2p-1\ge1$. If $r\ge2$, apply Case~1 with $K$ replaced by the single edge $\{y_1,z_1\}$ and $r$ replaced by $r-1$:
\[
\reg S/I(K\sqcup rK_2)^p=\reg S/I( rK_2)^p \ge \reg S/(y_1z_1)^p+(r-1)=(2p-1)+(r-1)\ \ge\ r .
\]
    \item Set $H=G\setminus N[F]$ and $c={\mathbf a}(N(F))$. We in particular have $\ell=t-c\le t$. If $H$ has no eligible cycle at power $\ell$, then $B_\ell(H)=-\infty$ and we are done. Otherwise, it suffices to bound each term of $B_\ell(H)$. Such a term is given by an induced odd cycle $C$ of $H$ of length at most $2\ell-1$ and an integer $p$ with $1\le p\le\ell-1$, and it equals $2(\ell-p)+1+\reg S/I(H\setminus N_H[C])^p$. We show three things.
\begin{enumerate}
\item[(a)] \emph{$C$ is eligible in $G$ at power $t$.} Since $C$ is induced in $H$ and $H$ is induced in $G$, $C$ is induced in $G$, and its length is at most $2\ell-1\le2t-1$.
\item[(b)] \emph{The cycle part drops by exactly $2c$.} We have $1\le p\le\ell-1\le t-1$, so $p$ is allowed in $B_t(G)$, and $2(\ell-p)+1=2(t-p)+1-2c$.
\item[(c)] \emph{The graph part does not increase.} $H\setminus N_H[C]$ is an induced subgraph of $G\setminus N_G[C]$. By part (1), $\reg S/I(H\setminus N_H[C])^p\le\reg S/I(G\setminus N_G[C])^p$.
\end{enumerate}
By (a), (b) and (c), the term is at most
\[
2(t-p)+1+\reg S/I(G\setminus N_G[C])^p-2c\ \le\ B_t(G)-2c .
\]
Taking the maximum over all terms gives $B_\ell(H)\le B_t(G)-2c$. \qedhere
    \end{enumerate}
\end{proof}

\section{Maximum-excess independent sets and vanishing}\label{sec:critical}

In this section we study independent sets $F$ that maximize $\mathbf a(F)-\mathbf a(N(F))$, and use them to choose vertex sets $W$ for which the local cohomology of $D^W$ in degree $\mathbf a$ vanishes, or reduces to that of a quotient of ordinary powers of a smaller graph. Throughout, we fix $t\ge1$ and $\mathbf a\in\mathbb Z_{\geq 0}^{|V(G)|}$.

\begin{definition}\label{def:excess}
Let $F$ be an independent set of $G$. The \emph{excess} of $F$ with respect to $\mathbf a$ is the integer
\[
e_{\mathbf a}(F):=\mathbf a(F)-\mathbf a(N(F)).
\]
The \emph{maximum excess} of $G$ with respect to $\mathbf a$ is
\[
\theta_{\mathbf a}(G):=\max\{e_{\mathbf a}(F):F\subseteq V(G)\text{ is independent}\}.
\]
\end{definition}

\begin{remark}\label{rem:positiveP}
Since $e_{\mathbf a}(\emptyset)=0$, we have $\theta_{\mathbf a}(G)\ge0$. Let $F$ be an independent set and $P=F\cap V(G)^+$. Then $P$ is independent, $\mathbf a(P)=\mathbf a(F)$ and $N(P)\subseteq N(F)$, so $e_{\mathbf a}(P)\ge e_{\mathbf a}(F)$. In particular, there is an independent set $P\subseteq V(G)^+$ with $e_{\mathbf a}(P)=\theta_{\mathbf a}(G)$.
\end{remark}

\begin{definition}\label{def:mepis}
An independent set $P\subseteq V(G)^{+}$ with $e_{\mathbf a}(P)=\theta_{\mathbf a}(G)$ is called a \emph{maximum-excess positive independent set}. For such a set $P$, we write $L_{P}=V(G)\setminus N[P]$.
\end{definition}

\noindent The condition $P\subseteq V(G)^+$ is imposed only on $P$; the independent sets $F$ considered below may contain zero-weight vertices.

\begin{example}\label{ex:excess}
Let $G$ be the path on the vertex set $\{u,v,w\}$ with the edges $\{u,v\}$ and $\{v,w\}$. If $a_u=1$ and $a_v=a_w=2$, then the excesses of its independent sets are
\[
\begin{aligned}
e_{\mathbf a}(\emptyset)&=0,\\
e_{\mathbf a}(\{u\})&=1-2=-1,\\
e_{\mathbf a}(\{w\})&=2-2=0,\\
e_{\mathbf a}(\{v\})&=2-3=-1,\\
e_{\mathbf a}(\{u,w\})&=3-2=1.
\end{aligned}
\]
Consequently, $\theta_{\mathbf a}(G)=1$, attained by the maximum-excess positive independent set $P=\{u,w\}$. In this case, $N(P)=\{v\}$ and $L=\emptyset$.
\end{example}

The next lemma shows that, for a maximum-excess positive independent set $P$, the weight on $N(P)$ can be matched into $P$. Its matching assertion is the integer-weighted form of Larson's Matching Lemma \cite[Lemma 2.2]{Larson}.

\begin{lemma}
\label{lem:hall}
Let $P$ be a maximum-excess positive independent set. For every $X\subseteq N(P)$, we have
\[
\mathbf a(N(X)\cap P)\geq \mathbf a(X).
\]
Consequently, there is a weighted matching $\mathcal H$ of $\Ga$
whose edges all join $N(P)$ to $P$, such that each $x_i\in N(P)$ lies in
exactly $a_i$ edges of $\mathcal H$.
In particular, for every independent set $F\subseteq N(P)$,
\[
\mathbf a(N(F))\geq \mathbf a(F).
\]
\end{lemma}

\begin{proof}
Let $X\subseteq N(P)$ and let
\[
P_0=P\setminus N(X).
\]
Since $P$ is independent, so is $P_0$. Moreover, no vertex of
$X$ is adjacent to a vertex of $P_0$. As $N(P_0)\subseteq N(P)$,
it follows that
\[
N(P_0)\subseteq N(P)\setminus X.
\]
Consequently,
\begin{align*}
e_{\mathbf a}(P_0)
&=\mathbf a(P_0)-\mathbf a(N(P_0))\\
&\geq
\mathbf a(P)-\mathbf a(N(X)\cap P)
-\mathbf a(N(P)\setminus X)\\
&=e_{\mathbf a}(P)
-\mathbf a(N(X)\cap P)+\mathbf a(X).
\end{align*}
By the maximality of $P$, we have
$e_{\mathbf a}(P_0)\leq e_{\mathbf a}(P)$. Therefore,
\[
\mathbf a(N(X)\cap P)\geq\mathbf a(X),
\]
as required.

For the matching assertion, let $H$ be the bipartite graph with vertex set $N(P)\cup P$ whose edges are the edges of $G$ joining $N(P)$ to $P$, and let $H^{\mathbf a}$ be the parallelization of $(H,\mathbf a|_H)$ (Definition~\ref{def:clone}). Then $H^{\mathbf a}$ is bipartite with parts
\[
\widetilde T=\{x_i^{(s)}: x_i\in N(P),\ 1\le s\le a_i\},\qquad \widetilde P=\{x_j^{(s')}: x_j\in P,\ 1\le s'\le a_j\},
\]
and $\{x_i^{(s)},x_j^{(s')}\}$ is an edge of $H^{\mathbf a}$ exactly when $\{x_i,x_j\}\in E(G)$. For $C\subseteq\widetilde T$ let $X(C)=\{x_i\in N(P): x_i^{(s)}\in C\text{ for some }s\}$. Every twin of every vertex of $N(X(C))\cap P$ is a neighbor of $C$ in $H^{\mathbf a}$, so by the inequality just proved,
\[
|N_{H^{\mathbf a}}(C)|\ \ge\ \mathbf a\bigl(N(X(C))\cap P\bigr)\ \ge\ \mathbf a(X(C))\ \ge\ |C|.
\]
By Hall's theorem \cite[Theorem~22.1]{Schrijver}, there is an injective map $\mu:\widetilde T\to\widetilde P$ such that $\{c,\mu(c)\}$ is an edge of $H^{\mathbf a}$ for every $c\in\widetilde T$. Let
\[
\mathcal H=\bigl\{\!\bigl\{\,\{x_i,x_j\}\ :\ x_i^{(s)}\in\widetilde T,\ \mu\bigl(x_i^{(s)}\bigr)=x_j^{(s')}\,\bigr\}\!\bigr\}.
\]
Each $x_i\in N(P)$ has exactly $a_i$ twins, each matched once, and no edge of $\mathcal H$ has both endpoints in $N(P)$; hence $\mathcal H_{x_i}=a_i$ (in particular $\mathcal H_{x_i}=0$ if $a_i=0$). Since $\mu$ is injective, $\mathcal H_{x_j}\le a_j$ for every $x_j\in P$. Finally, only positive vertices have twins, so every edge of $\mathcal H$ joins two positive vertices and lies in $\Ga$. Therefore $\mathcal H$ is a weighted matching of $\Ga$ with the required properties.

Finally, applying the first inequality with $X=F$, we obtain
\[
\mathbf a(N(F))
\geq\mathbf a(N(F)\cap P)
\geq\mathbf a(F),
\]
which completes the proof.
\end{proof}

\begin{remark}
    When all weights are equal to $1$, the matching assertion in
Lemma~\ref{lem:hall} recovers Larson's Matching Lemma:
for every critical independent set $X$ (an independent set maximizing $|X|-|N(X)|$), there exists a matching
from $N(X)$ into $X$ \cite[Lemma 2.2]{Larson}. We refer to $\mathcal H$ as the
\emph{Hall matching}. Its edges join positive vertices, so they lie
within positive components.
\end{remark}

The next lemma shows that if $P$ meets a union $Y$ of positive components, then adding the powers $x_w^{a_w+1}$, $w\in N(P)\cap N[Y]$, kills the local cohomology in degree $\mathbf a$. 

\begin{lemma}\label{lem:cone}
Let $P$ be a maximum-excess positive independent set, and let $L$ be as in Definition~\ref{def:mepis}. Let $Y$ be a union of positive components, and let $z\in P\cap Y$. If $W=N(P)\cap N[Y]$, then
\[
H^i_{\mathfrak m}(D^W)_{\mathbf a}=0
\qquad\text{for every }i.
\]
\end{lemma}

\begin{proof}
We verify the hypothesis of Lemma~\ref{lem:apex} for
\[
J_1=I(G)\sym{t}+Q_W,\qquad
J_2=I(G)^t+Q_W,
\]
with degree $\mathbf a$ and vertex $z$. Since $z\in P$ and
$P$ consists of positive vertices, we have
$z\notin W$ and $a_z>0$.

\begin{claim}
Let $F\subseteq V(G)\setminus\{z\}$ and $k\in\{1,2\}$. If $\x^{\mathbf a}\in J_kS_{F\cup\{z\}}$, then $\x^{\mathbf a}\in J_kS_F$.
\end{claim}

\begin{proof}[Proof of the claim]
If $F\cap W\neq\emptyset$ or $F$ is not independent, then $J_kS_F=S_F$ by Lemmas~\ref{lem:Q} and~\ref{lem:degreecomplex}. Thus, we may assume that $F$ is independent and $F\cap W=\emptyset$.

We first observe that $F\cup\{z\}$ is independent. Indeed,
vertices of $F$ belonging to $P$ are not adjacent to $z$,
since $P$ is independent. Vertices of $F$ belonging to $L$
are not adjacent to $z$, by the definition of $L$. Finally,
if $v\in F\cap N(P)$, then $v\notin W=N(P)\cap N[Y]$ and hence
$v$ has no neighbor in $Y$. In particular, $v$ is not adjacent
to $z$. We also observe that $F$ has no neighbor in $P\cap Y$. Indeed, this is clear for vertices of $F$ belonging to $P$ or $L$, and
if $v\in F\cap N(P)$, then $v\notin N[Y]$, which implies it has no neighbor in $Y$.

Since $F$ and $F\cup\{z\}$ are independent and disjoint from
$W$, Lemma~\ref{lem:Q} reduces the desired inclusion to the
corresponding inclusions for $I(G)^t$ and $I(G)\sym{t}$.
For an independent set $E$, write
\[
\omega(E)=\mathbf a(N(E))+\nu_{\mathbf a}(G\setminus N[E]),\qquad
\sigma(E)=\mathbf a(N(E))+\tau_{\mathbf a}(G\setminus N[E])
\]
for the left-hand sides of \eqref{eq:Do} and \eqref{eq:Ds}.
It is therefore enough to show that $\omega(F)=\omega(F\cup\{z\})$
and $\sigma(F)=\sigma(F\cup\{z\})$.

Since $Y$ is a union of positive components, no edge of $\Ga$ joins
$Y$ to $V(G)\setminus Y$. Hence, by Remark~\ref{rem:additive},
$\omega(E)=\omega_Y(E)+\omega_{\overline Y}(E)$, where
\[
\omega_Y(E)=\mathbf a(N(E)\cap Y)+\nu_{\mathbf a}\bigl(Y\setminus N[E]\bigr),\qquad
\omega_{\overline Y}(E)=\mathbf a(N(E)\setminus Y)+\nu_{\mathbf a}\bigl((G\setminus N[E])\setminus Y\bigr),
\]
and similarly $\sigma=\sigma_Y+\sigma_{\overline Y}$ with $\tau_{\mathbf a}$
in place of $\nu_{\mathbf a}$.

Put
\[
T=(N(P)\cap Y)\setminus N(F),\qquad
L'=(L\cap Y)\setminus N[F].
\]
The vertices of $G\setminus N[F]$ belonging to $Y$ are precisely
\[
(P\cap Y)\setminus F,\qquad T,\qquad L'.
\]
By the preceding observation, no vertex of $P\cap Y$ lies in $N(F)$, so $(P\cap Y)\setminus N[F]=(P\cap Y)\setminus F$. Fix a Hall matching $\mathcal H$ as in Lemma~\ref{lem:hall}, and let $\mathcal H'$ be the sub-multiset of $\mathcal H$ consisting of the
edges with an endpoint in $T$. It is a weighted matching in which each
$x_i\in T$ lies in exactly $a_i$ edges, and its edges join $T$ to
$(P\cap Y)\setminus F$. Indeed, let $\{x_i,x_j\}\in\mathcal H'$ with $x_i\in T$
and $x_j\in P$. Then $x_j$ is positive and adjacent to $x_i\in Y$, so
$x_j\in Y$, because $Y$ is a union of positive components; and
$x_j\notin F$, since otherwise $x_i\in N(F)$, contradicting $x_i\in T$.

Every edge in the subgraph induced by $Y\setminus N[F]$
that does not have both endpoints in $L'$ has an endpoint
in $T$. This follows from the fact that $P$ is independent
and no vertex of $L$ is adjacent to $P$.
We claim that
\[
\nu_{\mathbf a}(Y\setminus N[F])
=\mathbf a(T)+\nu_{\mathbf a}(L')
\]
and
\[
\tau_{\mathbf a}(Y\setminus N[F])
=\mathbf a(T)+\tau_{\mathbf a}(L').
\]

To establish the first equality, take $\mathcal H'$
together with an optimal $\mathbf a$-weighted matching in $L'$.
The two use disjoint sets of vertices, so their union is
an $\mathbf a$-weighted matching of $Y\setminus N[F]$, and hence
\[
\nu_{\mathbf a}(Y\setminus N[F])
\geq \mathbf a(T)+\nu_{\mathbf a}(L').
\]
Conversely, any $\mathbf a$-weighted matching contains at most
$\mathbf a(T)$ edges incident with $T$. All its remaining
edges must lie in $L'$. This gives the reverse inequality.

For the second equality, any weighted vertex cover must cover every
edge of $\mathcal H'$. Since $\mathcal H'$ has $\mathbf a(T)$ edges and
a vertex $x_i$ of the cover meets at most $a_i$ of them, the cover has
total weight at least $\mathbf a(T)$ on $T\cup(P\cap Y)$. In addition,
the edges induced by $L'$ require weight at least
$\tau_{\mathbf a}(L')$ on $L'$. As these two sets are disjoint,
we obtain
\[
\tau_{\mathbf a}(Y\setminus N[F])
\geq\mathbf a(T)+\tau_{\mathbf a}(L').
\]
On the other hand, $T$ together with a minimum-weight vertex
cover of $L'$ is a vertex cover of $Y\setminus N[F]$.
This proves the reverse inequality.

Since $F$ has no neighbor in $P\cap Y$, we have
$N(F)\cap Y=(N(F)\cap N(P)\cap Y)\sqcup(N(F)\cap L\cap Y)$.
It follows that $\omega_Y(F)$ and $\sigma_Y(F)$ are given by
\begin{equation}\label{eq:cone}
\mathbf a(N(P)\cap Y)
+\mathbf a(N(F)\cap L\cap Y)
+\begin{cases}
\nu_{\mathbf a}(L'),\\
\tau_{\mathbf a}(L'),
\end{cases}
\end{equation}
where the first alternative gives $\omega_Y(F)$ and the second
gives $\sigma_Y(F)$. Here we have used
\[
\mathbf a(N(F)\cap N(P)\cap Y)+\mathbf a(T)
=\mathbf a(N(P)\cap Y).
\]

We now replace $F$ by $F\cup\{z\}$. This set is again independent,
disjoint from $W$, and has no neighbor in $P\cap Y$, since $z\in P$ and
$P$ is independent; so \eqref{eq:cone} applies to it as well. The first
term of \eqref{eq:cone} does not depend on $F$. Since $z\in P$, all its
neighbors lie in $N(P)$; so $N(F\cup\{z\})\cap L=N(F)\cap L$, and the
second term and the set $L'$ are unchanged. Hence
$\omega_Y(F\cup\{z\})=\omega_Y(F)$ and $\sigma_Y(F\cup\{z\})=\sigma_Y(F)$.

Finally, the positive neighbors of $z$ lie in its positive component,
hence in $Y$. So passing from $F$ to $F\cup\{z\}$ adds to $N(\cdot)\setminus Y$
only zero-weight vertices, and removes from $(G\setminus N[\cdot])\setminus Y$
only zero-weight vertices, which meet no edge of $\Ga$. Hence
$\omega_{\overline Y}(F\cup\{z\})=\omega_{\overline Y}(F)$ and
$\sigma_{\overline Y}(F\cup\{z\})=\sigma_{\overline Y}(F)$.

Therefore $\omega(F\cup\{z\})=\omega(F)$ and
$\sigma(F\cup\{z\})=\sigma(F)$. By Lemma~\ref{lem:degreecomplex}, $\x^{\mathbf a}\in I(G)^tS_E$ exactly when $\omega(E)\ge t$, and $\x^{\mathbf a}\in I(G)\sym{t}S_E$ exactly when $\sigma(E)\ge t$, for $E=F$ and $E=F\cup\{z\}$. So the claim follows.
\end{proof}

\noindent The claim is the hypothesis of Lemma~\ref{lem:apex}, and the desired vanishing follows.
\end{proof}

For a vertex set $X$, a \emph{positive outside edge} of $X$ is an edge $\{x_i,x_j\}\in E(G)$ with $a_i,a_j>0$ and $x_i,x_j\notin X$; let $\operatorname{out}(X)$ be the number of positive outside edges of $X$. Let $U$ be the union of the non-bipartite positive components. Lemmas~\ref{lem:exchange}, \ref{lem:core}, \ref{lem:budget} and~\ref{lem:corevanish} are stated in the following setting.

\begin{setting}\label{set:zero}
Choose a maximum-excess positive independent set $P$ so that, among all independent sets $F$ with $e_{\mathbf a}(F)=\theta_{\mathbf a}(G)$,
\begin{enumerate}
\item $\mathbf a(P)$ is as large as possible, and
\item among the sets satisfying (1), $\operatorname{out}(P)$ is as large as possible.
\end{enumerate}
Such a $P$ exists due to Remark~\ref{rem:positiveP} and the definition of positive outside edges.
\end{setting}

The next lemma shows that an independent set $F\subseteq N(P)$ with $\mathbf a(N(F))=\mathbf a(F)$ is disjoint from~$N[U]$. 

\begin{lemma}\label{lem:exchange}
Let $P$ be as in Setting~\ref{set:zero}. If $F\subseteq N(P)$ is independent and ${\mathbf a}(N(F))={\mathbf a}(F)$, then $F\cap N[U]=\emptyset$, where $U$ is the union of non-bipartite positive components.
\end{lemma}

\begin{proof}
Let $F\subseteq N(P)$ be independent with $\mathbf a(N(F))=\mathbf a(F)$. By Lemma~\ref{lem:hall},
\[
\mathbf a(F)=\mathbf a(N(F))\geq\mathbf a(N(F)\cap P)\geq\mathbf a(F).
\]
Hence all these inequalities are equalities, that is,
\begin{equation}\label{eq:tight}
\mathbf a(N(F)\cap P)=\mathbf a(F)\qquad\text{and}\qquad \mathbf a(N(F)\setminus P)=0 .
\end{equation}
In particular, every neighbor of $F$ outside $P$ has weight zero. Let us take
$$Q=N(F)\cap P,\quad F_+=\{x_i\in F: a_i>0\},\quad Y=F_+\cup Q.$$ We claim that $Y\cap U=\emptyset$. Note that $Y\subseteq V(G)^{+}$. Moreover, $G[Y]$ is bipartite as $F_+$ and $Q$ are independent. Hence, $Y\cap U=\emptyset$. Now let $x_i\in F$. If $a_i>0$, then $x_i\in Y$, and thus, $x_i\notin U$. Also, $x_i\notin N(U)$, since two adjacent positive vertices lie in the same positive component and every vertex of $U$ is positive. If $a_i=0$, then $x_i\notin U$ as $U\subseteq V(G)^+$. Suppose $x_i\in N(U)$. Then there exists $x_j\in U$ such that $\{x_i,x_j\}$ is an edge. Note that $x_j\in N(F)$ is a positive vertex. Thus, $x_j\in Q$ by \eqref{eq:tight}. Since $Q\subseteq Y$, we have $x_j\in Y\cap U$. This is a contradiction to the fact that $Y\cap U=\emptyset$. Hence, $x_i\notin N(U)$ and Consequently, $F\cap N[U]=\emptyset$.

\end{proof}

\begin{lemma}\label{lem:core}
Let $P$ be as in Setting~\ref{set:zero}, and suppose that $U\neq\emptyset$ and $P\cap U=\emptyset$, where $U$ is the union of non-bipartite positive components. Then $N(P)\cap U=\emptyset$, and every nonempty independent $Q\subseteq U$ satisfies
\begin{equation}\label{eq:strict}
{\mathbf a}(N(Q)\cap U)>{\mathbf a}(Q).
\end{equation}
Moreover ${\mathbf a}(N(F))>{\mathbf a}(F)$ for every nonempty independent set $F\subseteq N[U]$.
\end{lemma}

\begin{proof}
Let us first show that $N(P)\cap U=\emptyset$. Since $P\subseteq V(G)^+$ and $P\cap U=\emptyset$, every vertex of $P$ lies in a bipartite positive component. Suppose $x_j\in N(P)\cap U$. Then $x_j$ is adjacent to some $x_i\in P$. Both $x_i$ and $x_j$ are positive, so they lie in the same positive component. But the component of $x_i$ is bipartite and the component of $x_j$ is not, a contradiction. Thus, $N(P)\cap U=\emptyset$.

We prove the strict inequality by contradiction. Suppose there is a nonempty independent set $Q\subseteq U$ with $\mathbf a(N(Q)\cap U)\le\mathbf a(Q)$. Let $P'=P\cup Q$. The sets $P$ and $Q$ are disjoint (as $P\cap U=\emptyset$) and independent. Since $N(P)\cap U=\emptyset$, we have $P'$ is independent. Note that $N(P')\subseteq N(P)\cup N(Q)$ and $N(Q)\cap V(G)^{+}\subseteq U$. Thus, we have $\mathbf a(N(Q))=\mathbf a(N(Q)\cap U)$ and
\begin{align*}
    e_{\mathbf a}(P')\ &\ge\ \mathbf a(P)+\mathbf a(Q)-\mathbf a(N(P))-\mathbf a(N(Q)\cap U)\\
    \ & =\ e_{\mathbf a}(P)+\mathbf a(Q)-\mathbf a(N(Q)\cap U)\\
    \ &\ge\ e_{\mathbf a}(P).
\end{align*}
Hence, $e_{\mathbf a}(P')=\theta_{\mathbf a}(G)$. Again, $\mathbf a(P')=\mathbf a(P)+\mathbf a(Q)>\mathbf a(P)$ as $Q$ is a nonempty set of positive vertices. This contradicts Setting~\ref{set:zero}(1).

For the moreover part, let $F\subseteq N[U]$ be a nonempty independent set. Write $F_+=\{x_i\in F:a_i>0\}$. If $x_i\in F_+$ is adjacent to $x_j\in U$, then $x_i\in U$. Thus, $F_+\subseteq U$. Let $F_+$ be a nonempty independent subset of $U$. Then $N(F_+)\cap U\subseteq N(F)$ and \eqref{eq:strict} together imply
\[
\mathbf a(N(F))\ \ge\ \mathbf a(N(F_+)\cap U)\ >\ \mathbf a(F_+)\ =\ \mathbf a(F).
\]
Now, assume $F_+=\emptyset$. Since $F(\neq \emptyset)\subseteq N[U]$, we pick $x_i\in F$. Then we have $a_i=0$, and thus, $x_i\in N[U]\setminus U$ as $U\subseteq V(G)^{+}$. Then there exists $x_j\in U\cap N(x_i)$. Note that $a_j>0$ and $x_j\in N(F)\setminus F$ as $F_+=\emptyset$. Hence, $\mathbf a(N(F))\ge a_j>0=\mathbf a(F)$.
\end{proof}

If $P\cap U=\emptyset$, we set $W=N[U]$. In this case, the local cohomology of $D^W$ in multidegree $\mathbf a$ is determined by $U$ only through the quantities $\nu_{\mathbf a}(U)$ and $\tau_{\mathbf a}(U)$, as described below.

\begin{lemma}\label{lem:switchU}
Let $W=N[U]$ and $K=G\setminus N[U]$, and let $S'$ be the polynomial ring in the variables of $K$. Use the convention that $I(K)^m=S'$ when $m\le0$. Then
\begin{enumerate}
\item every vertex of $N(U)$ has weight zero, and ${\mathbf a}(V(K))=|{\mathbf a}|-{\mathbf a}(U)$;
\item $I(K)^{t-\nu_{\mathbf a}(U)}\subseteq I(K)^{t-\tau_{\mathbf a}(U)}$; and, with $M'=I(K)^{t-\tau_{\mathbf a}(U)}/I(K)^{t-\nu_{\mathbf a}(U)}$,
\[
\dim_\Bbbk H^i_{\mathfrak m}(D^W)_{\mathbf a}=\dim_\Bbbk H^i_{\mathfrak m_K}(M')_{{\mathbf a}|_K}\qquad\text{for every } i.
\]
\end{enumerate}
\end{lemma}

\begin{proof}
With the convention that $I(K)^m=S'$ for $m\leq 0$, Lemma~\ref{lem:degreecomplex} also holds for $m\leq 0$, as both sides of \eqref{eq:Do} are then satisfied.

\textit{Proof of (1).} Let $x_i\in V(G)^+\setminus U$. Since adjacent positive vertices lie in the same positive component, $x_i\notin N(U)$. Thus, $x_i\notin N[U]$, that is, $x_i\in V(K)$. In particular, every vertex of $N(U)$ has weight zero, and every positive vertex of $K$ lies in a bipartite positive component of $G$. Since $V(G)=U\sqcup N(U)\sqcup V(K)$, we get ${\mathbf a}(V(K))=|{\mathbf a}|-{\mathbf a}(U)$.

\emph{Proof of (2).} By Remark~\ref{rem:nutau}, applied to $G[U]$, $\nu_{\mathbf a}(U)\le \tau_{\mathbf a}(U)$, so $I(K)^{t-\nu_{\mathbf a}(U)}\subseteq I(K)^{t-\tau_{\mathbf a}(U)}$. The module $M'$ over $S'$ equals $S'/I(K)^{t-\nu_{\mathbf a}(U)}$ when $\tau_{\mathbf a}(U)\ge t$, and it is $0$ when $\nu_{\mathbf a}(U)\ge t$. We apply Corollary~\ref{cor:compare} with $M=D^W$, ${\mathbf c}={\mathbf a}$ (so $Z=\emptyset$), $V'=V(K)$, $J_1'=I(K)^{t-\tau_{\mathbf a}(U)}$, $J_2'=I(K)^{t-\nu_{\mathbf a}(U)}$ and ${\mathbf c}'={\mathbf a}|_K$. Hypothesis~(1): by Lemma~\ref{lem:Q}, a set active for $D^W$ is disjoint from $W=N[U]$, hence contained in $V(K)$. Thus, Hypothesis~(1) of Corollary~\ref{cor:compare} is satisfied. For Hypothesis~(2), we consider the following two cases.

\textbf{Case 1:} Let $F\subseteq V(K)$ be independent. Then we have $U\cap N[F]=\emptyset$. Hence,
\[
N(F)=N_K(F)\sqcup\bigl(N(F)\cap N(U)\bigr) \text{ and } V(G\setminus N[F])=U\sqcup\bigl(N(U)\setminus N(F)\bigr)\sqcup V(K\setminus N_K[F]).
\]
The vertices of $N(U)$ have weight zero, so ${\mathbf a}(N(F))={\mathbf a}(N_K(F))$, and no edge of $(G\setminus N[F])_{\Ba}$ meets $N(U)$. Since no edge joins $U$ to $V(K)$, Remark~\ref{rem:additive} gives
\begin{align*}
{\mathbf a}(N(F))+\nu_{\mathbf a}(G\setminus N[F])&=\nu_{\mathbf a}(U)+{\mathbf a}(N_K(F))+\nu_{\mathbf a}(K\setminus N_K[F]),\\
{\mathbf a}(N(F))+\tau_{\mathbf a}(G\setminus N[F])&=\tau_{\mathbf a}(U)+{\mathbf a}(N_K(F))+\tau_{\mathbf a}(K\setminus N_K[F]).
\end{align*}
By the proof of (1), the positive vertices of $K\setminus N_K[F]$ induce a bipartite graph. Thus, Lemma~\ref{lem:clone} gives $\nu_{\mathbf a}(K\setminus N_K[F])=\tau_{\mathbf a}(K\setminus N_K[F])$. Combining this with Lemmas~\ref{lem:Q} and~\ref{lem:degreecomplex}, we obtain
\begin{align*}
\x^{\mathbf a}\in(I(G)^t+Q_W)S_F&\iff {\mathbf a}(N_K(F))+\nu_{\mathbf a}(K\setminus N_K[F])\ge t-\nu_{\mathbf a}(U)\\
&\iff \x^{{\mathbf a}|_K}\in I(K)^{t-\nu_{\mathbf a}(U)}S'_F,\\
\x^{\mathbf a}\in(I(G)\sym{t}+Q_W)S_F&\iff {\mathbf a}(N_K(F))+\nu_{\mathbf a}(K\setminus N_K[F])\ge t-\tau_{\mathbf a}(U)\\
&\iff \x^{{\mathbf a}|_K}\in I(K)^{t-\tau_{\mathbf a}(U)}S'_F .
\end{align*}

\textbf{Case 2:} If $F\subseteq V(K)$ is not independent, all four localized ideals are unit ideals. Note that the symbolic power of $G$ corresponds to an \emph{ordinary} power of $K$, because $\nu_{\Ba}=\tau_{\Ba}$ on every graph $K\setminus N_K[F]$.

 Finally, Hypothesis~(2) is satisfied and Corollary~\ref{cor:compare} gives (2).
\end{proof}

\section{Odd cycles and the bound $B_t(G)$}\label{sec:budget}

In this section we show that, when $P$ avoids $U$ and $W=N[U]$, the local cohomology of $D^W$ in degree ${\mathbf a}$ vanishes above $B_t(G)$. By Lemma~\ref{lem:switchU}, this amounts to bounding ${\mathbf a}(U)$ plus the regularities of $S/I(K)^{t-\nu_{\mathbf a}(U)}$ and $S/I(K)^{t-\tau_{\mathbf a}(U)}$ (the latter plus one) by $B_t(G)$, where $K=G\setminus N[U]$. The terms of $B_t(G)$ needed for this come from induced odd cycles inside $U$. As in Section~\ref{sec:critical}, $t\ge1$ and ${\mathbf a}\in\mathbb Z_{\geq 0}^{|V(G)|}$ are fixed.

The next lemma finds many pairwise anticomplete induced odd cycles in a weighted graph whose weighted matching number is small compared with its total weight.

\begin{lemma}\label{lem:cycles}
Let $\Gamma$ be a graph with a vector $\mathbf b$ of positive integer weights on $V(\Gamma)$ such that ${\mathbf b}(X)\le {\mathbf b}(N_\Gamma(X))$ for every independent set $X$ of $\Gamma$, where $N_\Gamma(X)$ is the set of vertices of $\Gamma$ outside $X$ adjacent to $X$. Let $\delta={\mathbf b}(V(\Gamma))-2\nu_{\mathbf b}(\Gamma)$. If $\delta\ge2$, then $\Gamma$ contains at least $\delta$ pairwise anticomplete induced odd cycles.
\end{lemma}

\noindent We apply the Gallai--Edmonds decomposition to the parallelization of $(\Gamma,\mathbf b)$; the neighborhood inequality bounds the singleton components, which leaves at least $\delta$ nontrivial odd components. Graph parallelizations and factor-critical graphs are used to study powers of edge ideals in \cite{LamTrung}.

\begin{proof}
Let $\Gamma^{\mathbf b}$ be the parallelization of $(\Gamma,\mathbf b)$ (Definition~\ref{def:clone}), with twins $x_i^{(1)},\ldots,x_i^{(b_i)}$ for each vertex $x_i$ of $\Gamma$. Since all weights are positive, $\Gamma^{\mathbf b}$ has $\mathbf b(V(\Gamma))$ vertices. By Lemma~\ref{lem:clone}, the matching number of $\Gamma^{\mathbf b}$ is $\nu_{\mathbf b}(\Gamma)$. A maximum matching of $\Gamma^{\mathbf b}$ covers $2\nu_{\mathbf b}(\Gamma)$ vertices, so it leaves exactly $\delta$ vertices uncovered.

Apply Lemma~\ref{fact:GE} to $\Gamma^{\mathbf b}$, and let $D_{\Gamma^{\mathbf b}}$, $A_{\Gamma^{\mathbf b}}=N(D_{\Gamma^{\mathbf b}})$ and $C_{\Gamma^{\mathbf b}}$ be the three sets defined there.

\emph{Step 1: $D_{\Gamma^{\mathbf b}}$, $A_{\Gamma^{\mathbf b}}$ and $C_{\Gamma^{\mathbf b}}$ are unions of whole twin classes.} Let $x_i^{(s)}$ and $x_i^{(s')}$ be two twins, and let $\sigma$ be the bijection of $V(\Gamma^{\mathbf b})$ exchanging them and fixing every other vertex. Since twins are non-adjacent and have the same neighbors, $\sigma$ is an automorphism of $\Gamma^{\mathbf b}$, and it maps maximum matchings to maximum matchings. If a maximum matching $M_0$ misses $x_i^{(s)}$, then $\sigma(M_0)$ misses $x_i^{(s')}$. Hence $\sigma(D_{\Gamma^{\mathbf b}})=D_{\Gamma^{\mathbf b}}$, and consequently $\sigma(A_{\Gamma^{\mathbf b}})=\sigma(N(D_{\Gamma^{\mathbf b}}))=N(D_{\Gamma^{\mathbf b}})=A_{\Gamma^{\mathbf b}}$ and $\sigma(C_{\Gamma^{\mathbf b}})=C_{\Gamma^{\mathbf b}}$. Let $A$ be the set of vertices of $\Gamma$ whose twins form $A_{\Gamma^{\mathbf b}}$. Then $|A_{\Gamma^{\mathbf b}}|=\mathbf b(A)$.

\emph{Step 2: the components of $\Gamma^{\mathbf b}\setminus A_{\Gamma^{\mathbf b}}$.} No edge joins $D_{\Gamma^{\mathbf b}}$ to $C_{\Gamma^{\mathbf b}}$, since every neighbor of $D_{\Gamma^{\mathbf b}}$ outside $D_{\Gamma^{\mathbf b}}$ lies in $A_{\Gamma^{\mathbf b}}$. Hence every component of $\Gamma^{\mathbf b}\setminus A_{\Gamma^{\mathbf b}}$ is a component of $\Gamma^{\mathbf b}[D_{\Gamma^{\mathbf b}}]$ or of $\Gamma^{\mathbf b}[C_{\Gamma^{\mathbf b}}]$. By Lemma~\ref{fact:GE}, the components of $\Gamma^{\mathbf b}[D_{\Gamma^{\mathbf b}}]$ are factor-critical, hence have an odd number of vertices, and $\Gamma^{\mathbf b}[C_{\Gamma^{\mathbf b}}]$ has a perfect matching, so each component of $\Gamma^{\mathbf b}[C_{\Gamma^{\mathbf b}}]$ has an even number of vertices. By Lemma~\ref{fact:GE},
\begin{equation}\label{eq:delta}
\delta=(\text{number of odd components of }\Gamma^{\mathbf b}\setminus A_{\Gamma^{\mathbf b}})-\mathbf b(A).
\end{equation}

\emph{Step 3: counting the odd components.} By Step~1, $\Gamma^{\mathbf b}\setminus A_{\Gamma^{\mathbf b}}=(\Gamma\setminus A)^{\mathbf b}$. Let $\Lambda$ be a component of $\Gamma\setminus A$. If $\Lambda$ has an edge, then the twins of the vertices of $\Lambda$ form a single component $\Lambda^{\mathbf b}$ of $\Gamma^{\mathbf b}\setminus A_{\Gamma^{\mathbf b}}$: every twin of $x_i$ is adjacent to every twin of each neighbor of $x_i$, and $\Lambda$ is connected. If $\Lambda$ is a single vertex $x_i$, then its twins form $b_i$ isolated vertices, each an odd component. Let $I_0$ be the set of isolated vertices of $\Gamma\setminus A$. Then $I_0$ is an independent set of $\Gamma$, and every neighbor in $\Gamma$ of a vertex of $I_0$ lies in $A$, that is, $N_\Gamma(I_0)\subseteq A$. By hypothesis, $\mathbf b(I_0)\le\mathbf b(N_\Gamma(I_0))\le\mathbf b(A)$. Hence, by \eqref{eq:delta},
\[
|\{\Lambda: \Lambda\text{ has an edge and }\Lambda^{\mathbf b}\text{ is odd}\}|=\delta+\mathbf b(A)-\mathbf b(I_0)\ \ge\ \delta .
\]

\emph{Step 4: each such $\Lambda$ contains an induced odd cycle of $\Gamma$.} Let $\Lambda$ have an edge with $\Lambda^{\mathbf b}$ odd. By Step~2, $\Lambda^{\mathbf b}$ is a component of $\Gamma^{\mathbf b}[D_{\Gamma^{\mathbf b}}]$, so it is factor-critical, and it has at least three vertices. A connected bipartite graph with parts $B_1$, $B_2$ and at least three vertices is not factor-critical: both parts are nonempty, deleting a vertex of $B_1$ leaves a perfect matching only if $|B_1|-1=|B_2|$, and deleting a vertex of $B_2$ leaves one only if $|B_2|-1=|B_1|$, and these cannot both hold. So $\Lambda^{\mathbf b}$ is not bipartite. If $\Lambda$ had a bipartition $X_{\Lambda}\sqcup Y_{\Lambda}$ into independent sets, then the twins of $X_{\Lambda}$ and the twins of $Y_{\Lambda}$ would be a bipartition of $\Lambda^{\mathbf b}$. Hence $\Lambda$ is not bipartite, and by Lemma~\ref{fact:oddcycle} a shortest odd cycle of $\Lambda$ is induced in $\Lambda$. Since $\Lambda$ is a component of the induced subgraph $\Gamma\setminus A$, the cycle is induced in $\Gamma$.

\emph{Step 5: the cycles are pairwise anticomplete.} Cycles obtained from distinct components of $\Gamma\setminus A$ are vertex-disjoint, and no edge of $\Gamma\setminus A$ joins them; since $\Gamma\setminus A$ is an induced subgraph of $\Gamma$, no edge of $\Gamma$ joins them either. Together with Step~3, this gives at least $\delta$ pairwise anticomplete induced odd cycles in $\Gamma$.
\end{proof}

\begin{example} 
For two disjoint triangles with all weights $1$: ${\mathbf b}(V(\Gamma))=6$ and $\nu_{\mathbf b}=2$ (one edge per triangle), so $\delta=6-4=2$, and indeed the two triangles are anticomplete induced odd cycles. The hypothesis holds: an independent set has at most one vertex per triangle, and each such vertex has two neighbors of weight $1$. For a single triangle $\delta=3-2=1$, and the lemma says nothing. 
\end{example}

\begin{lemma}\label{lem:budget}
Let $P$ be as in Setting~\ref{set:zero}, and suppose that $U\neq\emptyset$ and $P\cap U=\emptyset$. Let $K=G\setminus N[U]$. Then:
\begin{enumerate}
\item if $\nu_{\mathbf a}(U)\le t-1$, then ${\mathbf a}(U)+\reg S/I(K)^{t-\nu_{\mathbf a}(U)}\le B_t(G)$;
\item if $\tau_{\mathbf a}(U)\le t-1$, then ${\mathbf a}(U)+\reg S/I(K)^{t-\tau_{\mathbf a}(U)}+1\le B_t(G)$.
\end{enumerate}
\end{lemma}

\begin{proof}
\emph{Step 0: preliminary facts.}
\begin{enumerate}
\item[(a)] \emph{$\nu_{\mathbf a}(U)\ge1$.} Every component of $G[U]$ is non-bipartite, so it has an edge $e$; since $U\subseteq V(G)^+$, $\ms{e}$ is a weighted matching.
\item[(b)] \emph{$\nu_{\mathbf a}(U)\le\Ba(U)/2$.} If $M$ is a weighted matching of $G[U]_{\Ba}$, then $2|M|=\sum_{x_i\in U}M_{x_i}\le\Ba(U)$.
\item[(c)] \emph{If $\nu_{\mathbf a}(U)\le t-1$, then every induced odd cycle $C$ of $G[U]$ is an eligible cycle of $G$ at power $t$.} Let $C$ have length $2h+1$. It contains $h$ pairwise disjoint edges with positive endpoints, which form a weighted matching, so $h\le \nu_{\mathbf a}(U)\le t-1$, and the length is at most $2t-1$. Moreover, $C$ is induced in $G$ because $G[U]$ is.
\item[(d)] \emph{For every induced odd cycle $C$ of $G[U]$ and every $m\ge1$, $\reg S/I(K)^m\le\reg S/I(G\setminus N[C])^m$.} Since $N[C]\subseteq N[U]$, the graph $K$ is an induced subgraph of $G\setminus N[C]$; apply Lemma~\ref{lem:reg}(1).
\item[(e)] \emph{$\tau_{\mathbf a}(U)>\Ba(U)/2\ge \nu_{\mathbf a}(U)$.} Let $X$ be an independent set of $G[U]$ of maximum weight. If $x_i\in U\setminus X$ had no neighbor in $X$, then $X\cup\{x_i\}$ would be independent of larger weight, since $a_i>0$. Hence $N(X)\cap U=U\setminus X$. Since $U\neq\emptyset$, $X\neq\emptyset$, and \eqref{eq:strict} gives $\Ba(U\setminus X)>\Ba(X)$. By Remark~\ref{rem:nutau}, applied to $G[U]$, $\tau_{\mathbf a}(U)=\Ba(U)-\Ba(X)=\Ba(U\setminus X)$. Therefore $\tau_{\mathbf a}(U)>\Ba(U)/2$, and $\Ba(U)/2\ge \nu_{\mathbf a}(U)$ by (b).
\end{enumerate}
Since $U\neq\emptyset$ is not bipartite, $G[U]$ has an induced odd cycle (Lemma~\ref{fact:oddcycle}).

\begin{enumerate}
    \item Assume $\nu_{\mathbf a}(U)\le t-1$. By (a), $1\le t-\nu_{\mathbf a}(U)\le t-1$. Put $\delta=\Ba(U)-2\nu_{\mathbf a}(U)$, which is nonnegative by (b).

\emph{Case 1: $\delta\le1$.} Let $C$ be any induced odd cycle of $G[U]$. By (c), the pair $(C,t-\nu_{\mathbf a}(U))$ gives a term of $B_t(G)$, and by (d),
\[
\begin{aligned}
B_t(G)\ &\ge\ 2\nu_{\mathbf a}(U)+1+\reg S/I(G\setminus N[C])^{t-\nu_{\mathbf a}(U)}\\\
&\ge\ 2\nu_{\mathbf a}(U)+1+\reg S/I(K)^{t-\nu_{\mathbf a}(U)}\\
&\ge\ \Ba(U)+\reg S/I(K)^{t-\nu_{\mathbf a}(U)} ,
\end{aligned}
\]
as desired, where the last step uses $2\nu_{\mathbf a}(U)+1=\Ba(U)-\delta+1\ge\Ba(U)$.

\emph{Case 2: $\delta\ge2$.} We check the hypothesis of Lemma~\ref{lem:cycles} for $\Gamma=G[U]$ and $\mathbf b=\Ba|_U$, whose entries are positive. For $X=\emptyset$ it is trivial. For a nonempty independent set $X\subseteq U$, we have $N_{G[U]}(X)=N(X)\cap U$, and $\Ba(X)<\Ba(N(X)\cap U)$ by \eqref{eq:strict}. So Lemma~\ref{lem:cycles} gives pairwise anticomplete induced odd cycles $C_1,\ldots,C_\delta$ of $G[U]$. Let $C=C_1$, and for $j=2,\ldots,\delta$ choose an edge $f_j$ of $C_j$. Let $H'$ be the induced subgraph of $G$ on $V(K)\cup f_2\cup\cdots\cup f_\delta$. The endpoints of the $f_j$ lie in $U$, so they are not in $K$ and not adjacent to $K$; the $f_j$ are pairwise anticomplete because the $C_j$ are; and each $f_j$ is anticomplete to $C$, so $f_j\cap N[C]=\emptyset$. Together with $V(K)\cap N[C]=\emptyset$ from (d), this shows that $H'=K\sqcup(\delta-1)K_2$ and that $H'$ is an induced subgraph of $G\setminus N[C]$. By Lemma~\ref{lem:reg}(1) and~(2),
\[
\reg S/I(G\setminus N[C])^{t-\nu_{\mathbf a}(U)}\ \ge\ \reg S/I(H')^{t-\nu_{\mathbf a}(U)}\ \ge\ \reg S/I(K)^{t-\nu_{\mathbf a}(U)}+\delta-1 .
\]
By (c), the pair $(C,t-\nu_{\mathbf a}(U))$ gives a term of $B_t(G)$, so
\[
B_t(G)\ \ge\ 2\nu_{\mathbf a}(U)+1+\reg S/I(K)^{t-\nu_{\mathbf a}(U)}+\delta-1\ =\ \Ba(U)+\reg S/I(K)^{t-\nu_{\mathbf a}(U)} .
\]
\item Assume $\tau_{\mathbf a}(U)\le t-1$. Since $\tau_{\mathbf a}(U)\ge \nu_{\mathbf a}(U)\ge1$ by Remark~\ref{rem:nutau} and (a), we have $1\le t-\tau_{\mathbf a}(U)\le t-1$ and $\nu_{\mathbf a}(U)\le t-1$. By (e), $2\tau_{\mathbf a}(U)\ge\Ba(U)+1$. Let $C$ be any induced odd cycle of $G[U]$. By (c), the pair $(C,t-\tau_{\mathbf a}(U))$ gives a term of $B_t(G)$. Using (d) with $m=t-\tau_{\mathbf a}(U)$,
\begin{align*}
\Ba(U)+\reg S/I(K)^{t-\tau_{\mathbf a}(U)}+1\ \le\ 2\tau_{\mathbf a}(U)+1+\reg S/I(G\setminus N[C])^{t-\tau_{\mathbf a}(U)}\le\ B_t(G),
\end{align*}
as desired. \qedhere 
\end{enumerate}
\end{proof}

\begin{lemma}\label{lem:corevanish}
Let $P$ be as in Setting~\ref{set:zero}, and suppose that $U\neq\emptyset$ and $P\cap U=\emptyset$. Let $W=N[U]$. If $|{\mathbf a}|+i>B_t(G)$, then $H^i_{\mathfrak m}(D^W)_{\mathbf a}=0$.
\end{lemma}

\begin{proof}
Let $K$, $S'$ and $M'=I(K)^{t-\tau_{\mathbf a}(U)}/I(K)^{t-\nu_{\mathbf a}(U)}$ be as in Lemma~\ref{lem:switchU}, and suppose, to the contrary, that $H^i_{\mathfrak m}(D^W)_{\mathbf a}\neq0$. By Lemma~\ref{lem:switchU}(2), $H^i_{\mathfrak m_K}(M')_{{\mathbf a}|_K}\neq0$; in particular $M'\neq0$, so $\nu_{\mathbf a}(U)\le t-1$, since otherwise $I(K)^{t-\nu_{\mathbf a}(U)}=S'$ and $M'=0$. By \eqref{eq:reg} applied to $M'$, ${\mathbf a}(V(K))+i\le\reg M'$, and by Lemma~\ref{lem:switchU}(1),
\[
|{\mathbf a}|+i={\mathbf a}(U)+{\mathbf a}(V(K))+i\le {\mathbf a}(U)+\reg M' .
\]
We bound $\reg M'$. Note that regularities do not change when $I(K)^m$ is regarded in $S$. If $\tau_{\mathbf a}(U)\ge t$, then $M'=S'/I(K)^{t-\nu_{\mathbf a}(U)}$, and Lemma~\ref{lem:budget}(1) gives ${\mathbf a}(U)+\reg M'\le B_t(G)$. If $\tau_{\mathbf a}(U)\le t-1$, the short exact sequence $0\to M'\to S'/I(K)^{t-\nu_{\mathbf a}(U)}\to S'/I(K)^{t-\tau_{\mathbf a}(U)}\to0$ and Lemma~\ref{fact:ses}(1) give
\[
\reg M'\le\max\{\reg S'/I(K)^{t-\nu_{\mathbf a}(U)},\ \reg S'/I(K)^{t-\tau_{\mathbf a}(U)}+1\},
\]
and Lemma~\ref{lem:budget}(1),(2) give ${\mathbf a}(U)+\reg M'\le B_t(G)$. In both cases $|{\mathbf a}|+i\le B_t(G)$, a contradiction.
\end{proof}

\section{Proof of Theorem~\ref{thm:main} and Minh's conjecture}\label{sec:induction}

We first prove two lemmas which allow us, in a degree ${\mathbf a}\ge0$, to add powers of some variables to both ideals of $D_t(G)$ without changing its local cohomology above $B_t(G)$; this is how the proof of Theorem~\ref{thm:main} reduces to the quotients studied in Sections~\ref{sec:critical} and~\ref{sec:budget}. We then prove Theorem~\ref{thm:main} and deduce Minh's conjecture.

The first lemma is stated for any monomial quotient. Adding $x_w^{a_w+1}$ can affect degree ${\mathbf a}$ only through the degree that is $-1$ at $w$, so its hypothesis is the vanishing of local cohomology in such degrees.

\begin{lemma}\label{lem:delete}
Let $J_2\subseteq J_1$ be monomial ideals of $S$, $M=J_1/J_2$, ${\mathbf a}\in\mathbb Z_{\geq 0}^{|V(G)|}$, $W\subseteq V(G)$, and $r$ an integer. For $F\subseteq W$ let ${\mathbf a}^F$ be the vector equal to $-1$ on $F$ and to ${\mathbf a}$ elsewhere. Put $Q_W=(x_w^{a_w+1}:w\in W)$ and $M^W=(J_1+Q_W)/(J_2+Q_W)$. Suppose
\[
H^j_{\mathfrak m}(M)_{{\mathbf a}^F}=0\qquad\text{for every nonempty }F\subseteq W\text{ and every } j\ge r+|F|.
\]
Then $H^i_{\mathfrak m}(M)_{\mathbf a}\cong H^i_{\mathfrak m}(M^W)_{\mathbf a}$ for every $i\ge r+1$.
\end{lemma}

\begin{proof}
We use induction on $|W|$. If $W=\emptyset$, then $M^W=M$ and we are done. Now assume that  $W\neq\emptyset$. Pick $w\in W$, and set
\[
W'=W\setminus\{w\},\qquad C=\frac{J_1:x_w^{a_w+1}}{J_2:x_w^{a_w+1}}.
\]
By Lemma~\ref{lem:colonsum}, there is an exact sequence of $\mathbb Z^n$-graded modules
\[
0\to C(-(a_w+1)\mathbf e_w)\to M\to M^{\{w\}}\to0.
\]
For every $\mathbf d\in\mathbb Z^n$, Lemma~\ref{fact:lc}(1) gives the exact sequence
\begin{equation}\label{eq:lesdelete}
H^i_{\mathfrak m}(C)_{\mathbf d-(a_w+1)\mathbf e_w}\to H^i_{\mathfrak m}(M)_{\mathbf d}\to H^i_{\mathfrak m}(M^{\{w\}})_{\mathbf d}\to H^{i+1}_{\mathfrak m}(C)_{\mathbf d-(a_w+1)\mathbf e_w},
\end{equation}
since $H^i_{\mathfrak m}(C(-(a_w+1)\mathbf e_w))_{\mathbf d}=H^i_{\mathfrak m}(C)_{\mathbf d-(a_w+1)\mathbf e_w}$.

\emph{Step 1: $M$ and $M^{\{w\}}$ agree at ${\mathbf a}$.} Take $\mathbf d={\mathbf a}$ in \eqref{eq:lesdelete}. The vector ${\mathbf a}-(a_w+1)\mathbf e_w$ equals ${\mathbf a}^{\{w\}}$: its coordinate at $w$ is $a_w-(a_w+1)=-1<0$. Hence, by Lemma~\ref{lem:colonsum},
\[
\dim_\Bbbk H^i_{\mathfrak m}(C)_{{\mathbf a}^{\{w\}}}=\dim_\Bbbk H^i_{\mathfrak m}(M)_{{\mathbf a}^{\{w\}}},\qquad \dim_\Bbbk H^{i+1}_{\mathfrak m}(C)_{{\mathbf a}^{\{w\}}}=\dim_\Bbbk H^{i+1}_{\mathfrak m}(M)_{{\mathbf a}^{\{w\}}}.
\]
If $i\ge r+1$, then $i\ge r+|\{w\}|$ and $i+1\ge r+|\{w\}|$, so both of these vanish by hypothesis with $F=\{w\}$. Therefore the outer terms of \eqref{eq:lesdelete} vanish, and $H^i_{\mathfrak m}(M)_{\mathbf a}\cong H^i_{\mathfrak m}(M^{\{w\}})_{\mathbf a}$ for every $i\ge r+1$.

\emph{Step 2: the hypothesis passes to $M^{\{w\}}$ and $W'$.} Let $F\subseteq W'$ be nonempty and $j\ge r+|F|$. Take $\mathbf d={\mathbf a}^F$ and $i=j$ in \eqref{eq:lesdelete}; it contains the exact piece
\[
H^j_{\mathfrak m}(M)_{{\mathbf a}^F}\to H^j_{\mathfrak m}(M^{\{w\}})_{{\mathbf a}^F}\to H^{j+1}_{\mathfrak m}(C)_{{\mathbf a}^F-(a_w+1)\mathbf e_w}.
\]
The left term vanishes by hypothesis. Since $w\notin F$, the vector ${\mathbf a}^F-(a_w+1)\mathbf e_w$ equals ${\mathbf a}^{F\cup\{w\}}$, whose coordinate at $w$ is $-1$. So by Lemma~\ref{lem:colonsum} the right term has the same dimension as $H^{j+1}_{\mathfrak m}(M)_{{\mathbf a}^{F\cup\{w\}}}$, which vanishes by hypothesis because $j+1\ge r+|F|+1=r+|F\cup\{w\}|$. Hence $H^j_{\mathfrak m}(M^{\{w\}})_{{\mathbf a}^F}=0$.

\emph{Step 3: induction.} The module $M^{\{w\}}$ is again a quotient $J_1'/J_2'$ of monomial ideals, with $J_k'=J_k+(x_w^{a_w+1})$. Since $(J_k+(x_w^{a_w+1}))+Q_{W'}=J_k+Q_W$, we have $(J_1'+Q_{W'})/(J_2'+Q_{W'})=M^W$. By Step~2, $M^{\{w\}}$ and $W'$ satisfy the hypothesis of the lemma, and $|W'|<|W|$. By the induction hypothesis, $H^i_{\mathfrak m}(M^{\{w\}})_{\mathbf a}\cong H^i_{\mathfrak m}(M^W)_{\mathbf a}$ for every $i\ge r+1$. Combining this with Step~1 completes the proof.
\end{proof}

For $M=D_t(G)$, the degrees in the hypothesis of Lemma~\ref{lem:delete} have negative coordinates, and Lemma~\ref{lem:links} reduces them to smaller graphs. Using induction on the number of vertices, the next lemma turns this hypothesis into a condition on the weights: ${\mathbf a}(N(F))>{\mathbf a}(F)$ for every nonempty independent $F\subseteq W$. This lemma is a step of the proof of Theorem~\ref{thm:main}: it assumes the induction hypothesis of that proof. Since it is used twice, we state it separately.

\begin{lemma}\label{lem:deletable}
Let $t\ge1$. Assume that $G$ has an eligible cycle at power $t$, so that $B_t(G)$ is an integer (not $-\infty$), and that \eqref{eq:main} holds for every graph with fewer vertices than $G$, at every power. Let ${\mathbf a}\in\mathbb Z_{\geq 0}^{|V(G)|}$ and $W\subseteq V(G)$, and put
\[
Q_W=(x_w^{a_w+1}:w\in W),\qquad D^W=\frac{I(G)\sym{t}+Q_W}{I(G)^t+Q_W}.
\] If ${\mathbf a}(N(F))>{\mathbf a}(F)$ for every nonempty independent $F\subseteq W$, then
\[
H^i_{\mathfrak m}(D_t(G))_{\mathbf a}\cong H^i_{\mathfrak m}(D^W)_{\mathbf a}\qquad\text{whenever } |{\mathbf a}|+i>B_t(G) .
\]
\end{lemma}

\begin{proof}
Apply Lemma~\ref{lem:delete} to $M=D_t(G)$, with $J_1=I(G)\sym{t}$, $J_2=I(G)^t$ and $r=B_t(G)-|{\mathbf a}|$; then $M^W=D^W$. Its conclusion covers every $i\ge B_t(G)-|{\mathbf a}|+1$, that is, every $i$ with $|{\mathbf a}|+i>B_t(G)$. So it suffices to verify its hypothesis:
\[
H^j_{\mathfrak m}(D_t(G))_{{\mathbf a}^F}=0\qquad\text{for every nonempty }F\subseteq W\text{ and every }j\ge B_t(G)-|{\mathbf a}|+|F|.
\]
Fix such $F$ and $j$, and put ${\mathbf c}={\mathbf a}^F$. Then $Z({\mathbf c})=F$, and ${\mathbf c}_+$ agrees with ${\mathbf a}$ outside $F$ and is $0$ on $F$. Since $N(F)\cap F=\emptyset$, we have ${\mathbf c}_+(N(F))={\mathbf a}(N(F))$, and ${\mathbf c}_+$ and ${\mathbf a}$ agree on $V(G\setminus N[F])$.

If $F$ is not independent, the group vanishes by Lemma~\ref{lem:links}. Let $F$ be independent and $\ell=t-{\mathbf a}(N(F))$. If $\ell\le0$, the group vanishes by Lemma~\ref{lem:links}. Let $\ell\ge1$ and $H=G\setminus N[F]$; since $F\neq\emptyset$, $H$ has fewer vertices than $G$. Suppose, to the contrary, that $H^j_{\mathfrak m}(D_t(G))_{\mathbf c}\neq0$. By Lemma~\ref{lem:links},
\[
H^{j-|F|}_{\mathfrak m_H}(D_\ell(H))_{{\mathbf a}|_H}\neq0 .
\]
By \eqref{eq:reg}, the induction hypothesis \eqref{eq:main} for $H$, and Lemma~\ref{lem:reg}(3),
\[
{\mathbf a}(V(H))+j-|F|\ \le\ \reg D_\ell(H)\ \le\ B_\ell(H)\ \le\ B_t(G)-2{\mathbf a}(N(F)).
\]
Since $V(G)=F\sqcup N(F)\sqcup V(H)$, we have ${\mathbf a}(V(H))=|{\mathbf a}|-{\mathbf a}(F)-{\mathbf a}(N(F))$. Substituting and rearranging,
\[
j\ \le\ B_t(G)-|{\mathbf a}|+|F|-\bigl({\mathbf a}(N(F))-{\mathbf a}(F)\bigr)\ \le\ B_t(G)-|{\mathbf a}|+|F|-1,
\]
where the last step uses the hypothesis ${\mathbf a}(N(F))>{\mathbf a}(F)$ and the fact that both sides are integers. This contradicts $j\ge B_t(G)-|{\mathbf a}|+|F|$. Hence the hypothesis of Lemma~\ref{lem:delete} holds, and the lemma follows.
\end{proof}

We are now ready to prove Theorem~\ref{thm:main}.

\begin{proof}[Proof of Theorem~\ref{thm:main}]
We use induction on the number of vertices of $G$, proving \eqref{eq:main} for all powers $t$ at once. Note that $D_1(G)=0$ and thus the case $t=1$ is settled. Let $t\geq 2$. If $G$ has no eligible cycle at power $t$, then $D_t(G)=0$ by Lemma~\ref{lem:nocycle}, and \eqref{eq:main} holds. This covers every graph with at most two vertices. Thus, we may assume that $G$ has an eligible cycle at power $t$. Then $B_t(G)$ is an integer. We also assume that \eqref{eq:main} holds for every graph with fewer vertices than $G$ and every power. By \eqref{eq:reg}, it suffices to prove the following statement:
\begin{equation}\label{eq:goal}
\text{for every }{\mathbf c}\in\mathbb Z^{|V(G)|}\text{ and every }i,\qquad |{\mathbf c}|+i>B_t(G)\ \Longrightarrow\ H^i_{\mathfrak m}(D_t(G))_{\mathbf c}=0 .
\end{equation}
Fix ${\mathbf c}$ and $i$ with $|{\mathbf c}|+i>B_t(G)$. We consider two cases.

\medskip
\noindent\textbf{Case 1:} ${\mathbf c}$ has a negative entry. Let $Z=Z({\mathbf c})\neq\emptyset$ and ${\mathbf a}={\mathbf c}_+$. We shall prove (\ref{eq:goal}) by contraposition. Suppose $H^i_{\mathfrak m}(D_t(G))_{\mathbf c}\neq0$. By Lemma~\ref{lem:links}, $Z$ is independent, $\ell=t-{\mathbf a}(N(Z))\ge1$, and, with $H=G\setminus N[Z]$, we have
\[
H^{i-|Z|}_{\mathfrak m_H}(D_\ell(H))_{{\mathbf a}|_H}\neq0 .
\]
Since $Z\neq\emptyset$, $H$ has fewer vertices than $G$. By \eqref{eq:reg} and the induction hypothesis,
\[
{\mathbf a}(V(H))+i-|Z|\ \le\ \reg D_\ell(H)\ \le\ B_\ell(H).
\]
Since $V(G)=V(H)\sqcup N(Z)\sqcup Z$, ${\mathbf c}$ agrees with ${\mathbf a}$ outside $Z$, and $c_v\le-1$ for every $v\in Z$, we~get
\begin{align*}
|{\mathbf c}|+i&={\mathbf a}(V(H))+{\mathbf a}(N(Z))+\textstyle\sum_{v\in Z}c_v+i\\
&\leq {\mathbf a}(V(H))+{\mathbf a}(N(Z))+\textstyle\sum_{v\in Z}(-1)+i\\
&= {\mathbf a}(V(H))+(i-|Z|)+{\mathbf a}(N(Z))\\
&\le B_\ell(H)+{\mathbf a}(N(Z))\\
&\le B_t(G)-{\mathbf a}(N(Z))\ \le\ B_t(G),
\end{align*}
as desired, where the third inequality is Lemma~\ref{lem:reg}(3). Thus (\ref{eq:goal}) indeed holds. 

\medskip
\noindent\textbf{Case 2: ${\mathbf c}={\mathbf a}\in\mathbb Z_{\geq 0}^{|V(G)|}$.} We consider three subcases. 

\smallskip
\emph{Subcase 2.1: $G[V(G)^+]$ is bipartite.} Let $F$ be an independent set. The positive vertices of $G\setminus N[F]$ induce a subgraph of $G[V(G)^+]$, which is bipartite. By Lemma~\ref{lem:clone}(3), applied to $G\setminus N[F]$, we get $\nu_{\Ba}(G\setminus N[F])=\tau_{\Ba}(G\setminus N[F])$. Hence the inequalities in \eqref{eq:Do} and \eqref{eq:Ds} are the same, and $F$ is not active. A set that is not independent is not active by Lemma~\ref{lem:degreecomplex}. So no set is active, and Lemma~\ref{lem:strand} gives $H^i_{\mathfrak m}(D_t(G))_{\mathbf a}=0$, as desired.

\smallskip
We may now assume that $G[V(G)^+]$ is non-bipartite, so the union $U$ of the non-bipartite positive components is nonempty. We choose an independent set $P$ as in Setting~\ref{set:zero}. 

\smallskip
\emph{Subcase 2.2: $P\cap U\neq\emptyset$.} Let $W=N(P)\cap N[U]$. By Lemmas~\ref{lem:hall} and~\ref{lem:exchange}, we have ${\mathbf a}(N(F))>{\mathbf a}(F)$ for every nonempty independent set $F\subseteq W$. Indeed, since $F\subseteq W\subseteq N(P)$, Lemma~\ref{lem:hall} gives ${\mathbf a}(N(F))\ge {\mathbf a}(F)$; if equality held, then by Lemma~\ref{lem:exchange} no vertex of $F$ would lie in $U$ or be adjacent to $U$, that is, $F\cap N[U]=\emptyset$, contradicting $\emptyset\neq F\subseteq N[U]$. Thus, Lemma~\ref{lem:deletable} gives $H^i_{\mathfrak m}(D_t(G))_{\mathbf a}\cong H^i_{\mathfrak m}(D^W)_{\mathbf a}$. Pick $z\in P\cap U$. Since $U$ is a union of positive components, Lemma~\ref{lem:cone} with $Y=U$ and this $z$ gives $H^i_{\mathfrak m}(D^W)_{\mathbf a}=0$, as desired.

\smallskip
\emph{Subcase 2.3: $P\cap U=\emptyset$.} Let $W=N[U]$. By Lemma~\ref{lem:core}, we have ${\mathbf a}(N(F))>{\mathbf a}(F)$ for every nonempty independent set $F\subseteq W$. Thus, Lemma~\ref{lem:deletable} gives $H^i_{\mathfrak m}(D_t(G))_{\mathbf a}\cong H^i_{\mathfrak m}(D^W)_{\mathbf a}$ and  Lemma~\ref{lem:corevanish} implies $H^i_{\mathfrak m}(D^W)_{\mathbf a}=0$ as $|{\mathbf a}|+i>B_{t}(G)$.
\end{proof}

\begin{corollary}[Gap-free graphs]
If $G$ is gap-free, i.e., no two edges of $G$ are anticomplete, then  $\reg D_t(G)\le2t-1$.
\end{corollary}

\begin{proof}
Let $C$ be an eligible cycle and $1\le p\le t-1$. Fix an edge $\{u,v\}$ of $C$. Since $G$ is gap-free, every edge of $G$ meets $N[\{u,v\}]$, so $G\setminus N[\{u,v\}]$ has no edge. Since $N[\{u,v\}]\subseteq N[C]$, the graph $G\setminus N[C]$ has no edge either.  Hence $I(G\setminus N[C])=0$ and $\reg S/I(G\setminus N[C])^p=\reg S=0$, so the corresponding term of \eqref{eq:B} is $2(t-p)+1\le 2t-1$. Therefore $B_t(G)\le 2t-1$, and Theorem~\ref{thm:main} gives $\reg D_t(G)\le B_t(G)\le2t-1$.
\end{proof}

\noindent For comparison, upper bounds for the regularity of ordinary powers of edge ideals of gap-free graphs are given in \cite[Theorem 4.2]{BBH}. We are now ready to prove Minh's conjecture.

\begin{theorem}[Minh's conjecture]\label{thm:MinhConj}
    For every finite simple graph $G$, every $t\ge 1$ and every field,
\[\reg I(G)\sym{t}=\reg I(G)^t.\]
\end{theorem}

\begin{proof}
Note that what we want to show is equivalent to
\[
\reg S/I(G)\sym{t}=\reg S/I(G)^t .
\]
We proceed by induction on $t$. The base case $t=1$ is clear, as $I(G)^{(1)}=I(G)$. Now let $t\ge2$, and assume that $\reg S/I(H)\sym{p}=\reg S/I(H)^p$ for every graph $H$ and every integer $p$ with $1\le p\le t-1$.

\textbf{Step 1:} We shall show $\reg S/I(G)\sym{t}\ge B_t(G)$. If $G$ has no eligible cycle at power $t$, then $B_t(G)=-\infty$ and we are done. Otherwise, fix an eligible cycle $C$ and an integer $p$ with $1\le p\le t-1$, and set $H=G\setminus N[C]$. What we want to show is equivalent to
\begin{equation}\label{eq:step1}
\reg S/I(G)\sym{t}\ \ge\ 2(t-p)+1+\reg S/I(H)^p .
\end{equation}

\smallskip
Since no edge of $G$ joins a vertex of $C$ to a vertex of $H$, the induced subgraph of $G$ on $V(C)\cup V(H)$ is the disjoint union $C\sqcup H$. Hence $I(C\sqcup H)=I(C)+I(H)$, where $I(C)$ and $I(H)$ are generated in disjoint sets of variables.

\emph{Case 1: $H$ has an edge.} Then $I(C)$ and $I(H)$ are nonzero proper monomial ideals. By Lemma~\ref{fact:HNTT}(2) with $m=t$, the term $\reg A/I_{m-j+1}+\reg B/J_j$ with $j=p$ gives
\[
\reg S/I(C\sqcup H)\sym{t}\ \ge\ \reg S/I(C)\sym{t-p+1}+\reg S/I(H)\sym{p}.
\]
Let $\{u,v\}$ be an edge of $C$. It is an induced subgraph of $C$, and thus by Lemma~\ref{lem:reg}(1) we have 
\[
\begin{aligned}
\reg S/I(C)\sym{t-p+1}&\geq \reg \Bbbk[x_u,x_v]/(x_ux_v)\sym{t-p+1}=\reg \Bbbk[x_u,x_v]/(x_ux_v)^{t-p+1}\\
&= 2(t-p+1)-1=2(t-p)+1.
\end{aligned}
\] 
Since $p<t$, the induction hypothesis gives $\reg S/I(H)\sym{p}=\reg S/I(H)^p$. Finally, $C\sqcup H$ is an induced subgraph of $G$, and hence, by Lemma~\ref{lem:reg}(1),
\[
\reg S/I(G)\sym{t}\ \ge\ \reg S/I(C\sqcup H)\sym{t}\ \ge\ 2(t-p)+1+\reg S/I(H)^p ,
\]
which is \eqref{eq:step1}, as desired.

\emph{Case 2: $H$ has no edge.} Then $I(H)=0$. Again, an edge $\{u,v\}$ of $C$ is an induced subgraph of $G$, so by Lemma~\ref{lem:reg}(1) we have 
\[
\reg S/I(G)\sym{t}\ge \reg \Bbbk[x_u,x_v]/(x_ux_v)^t = 2t-1 \geq 2(t-p)+1 + 0= 2(t-p)+1 + \reg S/I(H)^p,
\]
and thus   \eqref{eq:step1} follows, as desired. This concludes Step~1.

\textbf{Step 2:} Now we will establish the equality. By Theorem~\ref{thm:main} and Step~1, we have
\[
\reg D_t(G)\ \le\ B_t(G)\ \le\ \reg S/I(G)\sym{t}.
\]
Consider the short exact sequence
\[
0\to D_t(G)\to S/I(G)^t\to S/I(G)\sym{t}\to0 .
\]
By Lemma~\ref{fact:ses}(2), $\reg S/I(G)^t\le\max\{\reg D_t(G), \ \reg S/I(G)\sym{t}\}=\reg S/I(G)\sym{t}$. This is one inequality. On the other hand, by Lemma~\ref{fact:ses}(3),
\[
\reg S/I(G)\sym{t}\ \le\ \max\{\reg D_t(G)-1,\ \reg S/I(G)^t\}\ \le\ \max\{\reg S/I(G)\sym{t}-1,\ \reg S/I(G)^t\},
\]
which implies that $\reg S/I(G)\sym{t}\leq \reg S/I(G)^t$. Therefore, $\reg S/I(G)\sym{t}= \reg S/I(G)^t$, as~desired.
\end{proof}


\begin{thebibliography}{99}
\bibitem{AN} C. Ahmed and M. R. Namiq, Regularity of symbolic powers of co-chordal edge ideals, preprint, arXiv:2608.20542, 2026.
\bibitem{BBH} A. Banerjee, S. K. Beyarslan and H. T. Hà, Regularity of powers of edge ideals: from local properties to global bounds, \emph{Algebr.\ Comb.} 3 (2020), 839--854.
\bibitem{BCGHJNSVV} C. Bocci, S. Cooper, E. Guardo, B. Harbourne, M. Janssen, U. Nagel, A. Seceleanu, A. Van Tuyl and T. Vu, The Waldschmidt constant for squarefree monomial ideals, \emph{J. Algebraic Combin.} 44 (2016), 875--904.
\bibitem{BH} W. Bruns and J. Herzog, \emph{Cohen--Macaulay Rings}, Cambridge Stud.\ Adv.\ Math.\ 39, Cambridge University Press, 1993.
\bibitem{CHHKTT} G. Caviglia, H. T. Hà, J. Herzog, M. Kummini, N. Terai and N. V. Trung, Depth and regularity modulo a principal ideal, \emph{J. Algebraic Combin.} 49 (2019), 1--20.
\bibitem{CM20} B. Chakraborty and M. Mandal, Invariants of the symbolic powers of edge ideals, \emph{J. Algebra Appl.} 19 (2020), 2050184.
\bibitem{CEM} T. Chau, N. Erey and A. Maithani, The Scarf complex of squarefree powers, symbolic powers of edge ideals, and cover ideals of graphs, \emph{Comm.\ Algebra} 54 (2026), 982--1001.
\bibitem{ChenHu} H. Chen and Y. Hu, A proof of Minh's conjecture, \emph{arXiv preprint} arXiv:2611.41902 (2026).
\bibitem{DDGHN} H. Dao, A. De Stefani, E. Grifo, C. Huneke and L. Núñez-Betancourt, Symbolic powers of ideals, in: \emph{Singularities and Foliations. Geometry, Topology and Applications}, Springer Proc.\ Math.\ Stat.\ 222, Springer, Cham, 2018, 387--432.
\bibitem{DHS} H. Dao, C. Huneke and J. Schweig, Bounds on the regularity and projective dimension of ideals associated to graphs, \emph{J. Algebraic Combin.} 38 (2013), 37--55.
\bibitem{EisCA} D. Eisenbud, \emph{Commutative Algebra with a View Toward Algebraic Geometry}, GTM 150, Springer, 1995.
\bibitem{EisSyz} D. Eisenbud, \emph{The Geometry of Syzygies}, GTM 229, Springer, 2005.
\bibitem{FMR} A. Ficarra, S. Moradi and T. Römer, Componentwise linear symbolic powers of edge ideals and Minh's conjecture, \emph{J. Algebraic Combin.} 62 (2025).
\bibitem{GHOS} Y. Gu, H. T. Hà, J. L. O'Rourke and J. W. Skelton, Symbolic powers of edge ideals of graphs, \emph{Comm.\ Algebra} 48 (2020), 3743--3760.
\bibitem{HaMinh} H. T. Hà and N. C. Minh, Relative Hochster--Takayama formula and Cohen--Macaulay monomial ideal quotients, preprint, arXiv:2601.20233, 2026.
\bibitem{HNTT} H. T. Hà, H. D. Nguyen, N. V. Trung and T. N. Trung, Symbolic powers of sums of ideals, \emph{Math.\ Z.} 294 (2020), 1499--1520.
\bibitem{HaTrung} H. T. Hà and N. V. Trung, Membership criteria and containments of powers of monomial ideals, \emph{Acta Math.\ Vietnam.} 44 (2019), 117--139.
\bibitem{HPV} N. T. Hang, M. H. Pham and T. Vu, Regularity of powers and symbolic powers of edge ideals of cubic circulant graphs, \emph{Ann.\ Comb.} 30 (2026), 177--193.
\bibitem{HHZ} J. Herzog, T. Hibi and X. Zheng, Dirac's theorem on chordal graphs and Alexander duality, \emph{European J. Combin.} 25 (2004), 949--960.
\bibitem{JK} A. V. Jayanthan and R. Kumar, Regularity of symbolic powers of edge ideals, \emph{J. Pure Appl.\ Algebra} 224 (2020), 106306.
\bibitem{KKS} A. Kumar, R. Kumar and R. Sarkar, Certain algebraic invariants of edge ideals of join of graphs, \emph{J. Algebra Appl.} 20 (2021), 2150099.
\bibitem{KS} A. Kumar and S. Selvaraja, Upper bounds for the regularity of symbolic powers of certain classes of edge ideals, \emph{J. Algebra Appl.} 22 (2023), 2350016.
\bibitem{LamTrung} H. M. Lam and N. V. Trung, Associated primes of powers of edge ideals and ear decompositions of graphs, \emph{Trans.\ Amer.\ Math.\ Soc.} 372 (2019), 3211--3236.
\bibitem{Larson} C. E. Larson, The critical independence number and an independence decomposition, \emph{European J. Combin.} 32 (2011), 294--300.
\bibitem{LM}
V. E. Levit and E. Mandrescu, Critical independent sets and K\H{o}nig--Egerv\'ary graphs, \emph{Graphs Combin.} 28 (2012), 243--250.

\bibitem{LP} L. Lovász and M. D. Plummer, \emph{Matching Theory}, Annals of Discrete Math.\ 29, North-Holland, 1986.
\bibitem{MNPTV} N. C. Minh, L. D. Nam, T. D. Phong, P. T. Thuy and T. Vu, Comparison between regularity of small symbolic powers and ordinary powers of an edge ideal, \emph{J. Combin. Theory Ser. A} 190 (2022), 105621.
\bibitem{MT} N. C. Minh and N. V. Trung, Cohen--Macaulayness of monomial ideals and symbolic powers of Stanley--Reisner ideals, \emph{Adv.\ Math.} 226 (2011), 1285--1306.
\bibitem{MV} N. C. Minh and T. Vu, Regularity of powers of Stanley--Reisner ideals of one-dimensional simplicial complexes, \emph{Math.\ Nachr.} 296 (2023), 3539--3558.
\bibitem{Muta} Y. Muta, Comparisons between ordinary and symbolic powers of edge ideals with respect to regularity and depth, preprint, arXiv:2609.05945, 2026.
\bibitem{NV} H. D. Nguyen and T. Vu, Powers of sums and their homological invariants, \emph{J. Pure Appl.\ Algebra} 223 (2019), 3081--3111.
\bibitem{Schrijver} A. Schrijver, \emph{Combinatorial Optimization: Polyhedra and Efficiency}, Springer, 2003.
\bibitem{SF19} S. A. Seyed Fakhari, On the regularity of small symbolic powers of edge ideals of graphs, \emph{Math.\ Scand.} 129 (2023), 39--59.
\bibitem{SFCW} S. A. Seyed Fakhari, Regularity of symbolic powers of edge ideals of Cameron--Walker graphs, \emph{Comm.\ Algebra} 48 (2020), 5215--5223.
\bibitem{SFchordal} S. A. Seyed Fakhari, Regularity of symbolic powers of edge ideals of chordal graphs, \emph{Kyoto J. Math.} 62 (2022), 753--762.
\bibitem{SFuni} S. A. Seyed Fakhari, Regularity of symbolic powers of edge ideals of unicyclic graphs, \emph{J. Algebra} 541 (2020), 345--358.
\bibitem{SVV} A. Simis, W. V. Vasconcelos and R. H. Villarreal, On the ideal theory of graphs, \emph{J. Algebra} 167 (1994), 389--416.
\bibitem{Takayama} Y. Takayama, Combinatorial characterizations of generalized Cohen--Macaulay monomial ideals, \emph{Bull.\ Math.\ Soc.\ Sci.\ Math.\ Roumanie} 48(96) (2005), 327--344.
\bibitem{Zhang} C.-Q. Zhang, Finding critical independent sets and critical vertex subsets are polynomial problems, \emph{SIAM J. Discrete Math.} 3 (1990), 431--438.
\end{thebibliography}
\end{document}